\documentclass[a4paper,12pt]{article}
\usepackage[a4paper, total={6in,10in}]
{geometry}
\usepackage{amsmath}
\usepackage[utf8]{inputenc}
\usepackage{fullpage}
\usepackage{amssymb}
\usepackage{amsfonts}
\usepackage{amsthm}
\usepackage{graphicx}
\usepackage{cancel}
\usepackage{float}
\usepackage{cite}
\usepackage{algorithm2e}
\usepackage{comment}
\usepackage{enumitem}
\usepackage{mathrsfs}
\newtheoremstyle{dotless}{}{}{\itshape}{}{\bfseries}{}{ }{}
\theoremstyle{dotless}
\newtheorem{theorem}{Theorem}[section]
\newtheorem{corollary}{Corollary}[section]
\newtheorem{lemma}{Lemma}[section]

\theoremstyle{definition}

\theoremstyle{definition}

\theoremstyle{definition}

\title{Maximum signless Laplacian spectral radius of bowtie-free graphs and characterization of extremals}

\author{Mainak Basunia\thanks{Department of Mathematics, Indian Institute of Technology Kharagpur, Kharagpur 721302, India. Email: leo28mynnix@gmail.com}\and Pratima Panigrahi\thanks{Department of Mathematics, Indian Institute of Technology Kharagpur, Kharagpur 721302, India. Email: pratima@maths.iitkgp.ac.in}}

\date{}
\begin{document}
\maketitle
\baselineskip=0.25in

\begin{abstract}
A bowtie is the graph formed by two triangles
sharing exactly one vertex. In this paper,
we determine the maximum signless Laplacian
spectral radius of connected bowtie-free graphs
with a prescribed number $m$ of edges and
minimum degree at least two, and characterize
the unique extremal graph for every admissible
size. Our results reveal distinct extremal
structures for odd and even values of $m$,
with exceptional small even-size cases.
Furthermore, we establish an interesting 
parity-dependent nonmonotonicity phenomenon:
for every even $m\ge8$, the maximum
signless Laplacian spectral radius is
strictly smaller than the corresponding
maxima for both $m-1$ and $m+1$ edges.


\end{abstract}

%-----------------------------
%-----------------------------

\section{Introduction}\label{sec1}

Throughout this paper, all graphs are finite, simple,
and undirected. For a graph $G$, let $V(G)$
and $E(G)$ denote its vertex and edge sets, and let
$n=|V(G)|$ and $m=|E(G)|$ denote its order and size,
respectively. For $v\in V(G)$, let $N_G(v)$ denote
the neighborhood of $v$ and
$N_G[v]=N_G(v)\cup\{v\}$ its closed neighborhood.
The degree of $v$ is $d_G(v)=|N_G(v)|$, and the
maximum and minimum degrees of $G$ are denoted by
$\Delta(G)$ and $\delta(G)$, respectively.
A vertex of degree one is called a pendant vertex or a leaf.
When $G$ is clear from the context, we write
$N(v)$ and $d(v)$ instead of $N_G(v)$ and $d_G(v)$.
For $S\subseteq V(G)$, let $G[S]$ denote the
subgraph of $G$ induced by $S$, and let $e(S)$
be the number of edges of $G[S]$. For disjoint
subsets $S,T\subseteq V(G)$, let $e(S,T)$ denote
the number of edges with one endpoint in $S$
and the other in $T$. The matching number of $G$ is the maximum
cardinality of a set of pairwise vertex-disjoint
edges in $G$.

For a square matrix $Z$, let $\lambda(Z)$
denote its spectral radius, that is, the
maximum modulus of its eigenvalues.
If all eigenvalues of $Z$ are real, we denote
its largest eigenvalue by $\lambda_{\max}(Z)$. Let $G$ be a graph
with vertex set $V(G)=\{v_1,\ldots,v_n\}$.
The adjacency matrix of $G$, denoted by $A(G)$,
is the $n\times n$ matrix whose $(i,j)$-entry
is $1$ if $v_i$ and $v_j$ are adjacent, and
$0$ otherwise. The spectral radius of $A(G)$,
denoted by $\rho(G)$, is called the adjacency
spectral radius of $G$. Let $D(G)$ be the diagonal
matrix whose diagonal entries are the degrees
of the vertices of $G$. The signless Laplacian
matrix of $G$ is defined by
$Q(G)=D(G)+A(G)$, and its spectral radius,
denoted by $q(G)$, is called the signless
Laplacian spectral radius or the $Q$-index of
$G$. Since $A(G)$ and $Q(G)$ are nonnegative symmetric
matrices, the Perron--Frobenius theorem
\cite{matrix_by_horn_johnson} implies that $\rho(G)=\lambda_{\max}(A(G))$ and $q(G)=\lambda_{\max}(Q(G))$. If $G$ is connected, then $Q(G)$ is
irreducible. Consequently, $q(G)$ is a simple
eigenvalue of $Q(G)$ with a unique positive
unit eigenvector, called the Perron vector
of $Q(G)$.

We denote by $P_n$, $C_n$, and $K_n$ the path,
cycle, and complete graph on $n$ vertices,
respectively, and by $K_{n_1,n_2}$ the complete
bipartite graph with partite sets of sizes
$n_1$ and $n_2$. In particular, $K_{1,n-1}$
is called the star on $n$ vertices. For positive integers $a_1,\ldots,a_s$,
where $s\ge2$, the theta graph $\theta(a_1,\ldots,a_s)$ is formed by $s$
internally disjoint paths of lengths
$a_1,\ldots,a_s$ joining the same
pair of vertices. These two common end vertices
are called the terminal vertices of the theta graph. When a path of length $a$
occurs $r$ times, we abbreviate these
repetitions by $a^r$. For example,
$\theta(1,2,2,2,3)=\theta(1,2^3,3)$.
In particular, $\theta(1,2)=C_3$.

Let $\mathcal{F}$ be a family of graphs.
A graph $G$ is called $\mathcal{F}$-free if it
contains no member of $\mathcal{F}$ as a subgraph.
When $\mathcal{F}=\{F\}$, we simply say that
$G$ is $F$-free.
The classical Tur\'an-type problem seeks
the maximum number of edges in an $F$-free
graph of prescribed order~\cite{history_by_furedi}.
Its spectral analogue, formulated by
Nikiforov~\cite{spectral_rad_without_by_nikiforov_2010},
concerns the maximum adjacency spectral radius
under the same restriction.
This problem has been studied for various
forbidden subgraphs
\cite{spectral_linear_forests_by_chen,
spectral_disjoint_cliques_by_ni,
maximum_spec_rad_friendship_by_cioaba}.
Analogous extremal problems for the signless
Laplacian spectral radius have also received
considerable attention
\cite{maxima_Q_index_by_freitas_nikiforov_patuzzi,
signless_2k3_by_zhang_wang,
signless_no_intersecting_triangles_by_zhao}.
Another important direction concerns graphs
with prescribed size rather than order.
Brualdi and Hoffman~\cite{spectral_rad_by_brualdi_hoffman_1985}
initiated the study of maximizing the adjacency
spectral radius of graphs with a given number
of edges. Subsequent investigations have
considered various forbidden-subgraph
restrictions
\cite{spectral_extrema_size_forbidden_fan_friendship_theta_by_li,
spectral_f2_free_by_chen,
maximum_theta_by_gao_2026_dam}.
For the signless Laplacian spectral radius,
fixed-size extremal problems have also been
studied under forbidden-subgraph and
minimum-degree restrictions
\cite{chen_wang_zhai_2022_q_cycles,
liu_miao_xue_2023_q_triangle,
miao_liu_xue_2023_q_oddcycles,
basunia2026characterizationpair,
wang_2024_q_leaffree}.

The friendship graph $F_t$ is formed by $t$
triangles sharing exactly one common vertex.
In particular, $F_2$ is called the bowtie graph.
Spectral extremal problems for $F_t$-free
graphs of prescribed order have been studied
for both the adjacency and signless Laplacian
spectral radii
\cite{maximum_spec_rad_friendship_by_cioaba,
zhai_liu_xue_2022_friendship,
signless_no_intersecting_triangles_by_zhao}.
For bowtie-free graphs, Li et al.\
\cite{spec_ext_by_li_lu_peng}
investigated the adjacency spectral radius
under fixed-order and fixed-size restrictions,
while Chen et al.~\cite{spectral_f2_free_by_chen}
further studied the even-size case. 

For the signless Laplacian spectral radius,
Chang et al.~\cite{chang_tam_wu_2011_partitioned}
established that the maximum among connected
graphs with prescribed size is attained by
a star, which is itself bowtie-free.
Thus, forbidding the bowtie alone does not
affect this maximum.
On the other hand, Wang
\cite{wang_2024_q_leaffree}
characterized the signless Laplacian
spectral radius maximizers among leaf-free
graphs with prescribed size, whose extremal
structures contain a bowtie for $m\ge12$.
Related fixed-size signless Laplacian
extremal problems under structural and
minimum-degree restrictions have also
been investigated
\cite{maxima_delta_by_guo_zhang,
maxima_Q_delta_by_liu_wang}.

These observations motivate the study
of bowtie-free graphs with
prescribed size and minimum degree
at least two. Specifically, we determine
the maximum signless Laplacian spectral
radius in this graph class and characterize
the extremal graphs for every
admissible size. Our results also reveal
distinct extremal structures for odd
and even sizes.
The main results are stated below.

\begin{theorem}\label{r1}
Let $G$ be a connected bowtie-free graph
with $m=2k+1$ edges, where $k\ge1$,
and $\delta(G)\ge2$. Then $q(G)\le
\frac{k+4+\sqrt{k^2+8k}}{2}$,
with equality if and only if
$G\cong\theta(1,2^k)$.
\end{theorem}

\begin{theorem}\label{r2}
Let $G$ be a connected bowtie-free graph
with $m=2k$ edges, where $k\ge2$,
and $\delta(G)\ge2$. Then the following hold.
\begin{enumerate}[label= {\upshape (\roman*)}]
\item If $k=2$, then $G\cong C_4$
and $q(G)=4$.

\item If $k=3$, then $q(G)\le6$,
with equality if and only if
$G\cong K_4$.

\item If $k\ge4$, then $q(G)\le q_k$, where $q_k$ is
the largest root of $z^3-(k+6)z^2+(3k+14)z-16=0$.
Equality holds if and only if
$G\cong\theta(1,2^{k-2},3)$.
\end{enumerate}
\end{theorem}

Theorems~\ref{r1} and~\ref{r2}
also reveal an interesting
nonmonotonicity in the maximum
signless Laplacian spectral radius
as the prescribed size varies.
We record this consequence below.

\begin{corollary}\label{cor:bowtie-parity}
For each integer $m\ge3$, let
$F(m)$ denote the maximum signless
Laplacian spectral radius among
connected bowtie-free graphs $G$
with $m$ edges and $\delta(G)\ge2$.
Then, for every integer $k\ge4$, $F(2k-1)>F(2k)<F(2k+1)$.
In particular, $F(m)$ has a strict
local minimum at every even integer
$m\ge8$.
\end{corollary}

The remainder of the paper is organized as follows.
Section~\ref{sec2} presents the necessary
preliminaries. Section~\ref{sec3} contains
the proof of Theorem~\ref{r1}, while
Section~\ref{sec4} is devoted to the proof
of Theorem~\ref{r2} and concludes with
the parity-dependent nonmonotonicity result
stated in Corollary~\ref{cor:bowtie-parity}.

%-----------------------------
%-----------------------------

\section{Preliminaries}\label{sec2}

In this section, we present some spectral
and structural results that will be used
in the proofs of our main theorems. We first recall the Rayleigh quotient
characterization of the signless Laplacian
spectral radius. For any graph $G$ and any
real vector $X=(X_v)_{v\in V(G)}$, we have 
\begin{align}\label{eq11}
    X^TQ(G)X=\sum_{uv\in E(G)}(X_u+X_v)^2,\qquad q(G)=\max_{X\ne0}
\frac{\sum_{uv\in E(G)}
(X_u+X_v)^2}
{\sum_{v\in V(G)}X_v^2}.
\end{align}
For a positive integer $r$, let $\overline{K}_r$
denote the edgeless graph on $r$ vertices. Let $Z$ be a real symmetric matrix of order $n$,
and let $\mathcal{P}=\{V_1,\ldots,V_s\}$ be a
partition of $\{1,\ldots,n\}$.
For $1\le i,j\le s$, let $Z_{ij}$ denote the
submatrix of $Z$ whose rows are indexed by
$V_i$ and columns are indexed by $V_j$. If every row of $Z_{ij}$ has the same sum
$b_{ij}$ for each $i,j$, then $\mathcal{P}$
is called an equitable partition of $Z$,
and the matrix $B=(b_{ij})_{s\times s}$
is called the corresponding quotient matrix.

\begin{lemma}
\textup{\cite{spectra_by_brouwer_haemers,
algebraic_graph_theory_by_godsil,
distance_signless_laplacian_by_atik}}
\label{lem4}
Let $B$ be the quotient matrix corresponding
to an equitable partition of a real symmetric
matrix $Z$. Then every eigenvalue of $B$
is also an eigenvalue of $Z$. Moreover,
if $Z$ is nonnegative and irreducible,
then $\lambda_{\max}(B)=\lambda_{\max}(Z)$.
\end{lemma}

\begin{lemma}\label{lem11}
Let $Z$ be a nonnegative irreducible
real symmetric matrix of order $n$,
and let $Y>0$ be a positive column vector.
If $ZY\le aY$ coordinatewise for some
real number $a$, with strict inequality
in at least one coordinate, then
$\lambda(Z)<a$.
\end{lemma}

\begin{proof}
By the Perron--Frobenius theorem
\cite{matrix_by_horn_johnson}, there
exists a positive eigenvector $X>0$
of $Z$ corresponding to $\lambda(Z)$.
Thus, $ZX=\lambda(Z)X$. Since $Z$ is symmetric, we also have $X^TZ=\lambda(Z)X^T$.
The inequality $ZY\le aY$ holds
coordinatewise and is strict in at
least one coordinate. Since $X>0$,
multiplying by $X^T$ gives $X^TZY<aX^TY$. Consequently, $\lambda(Z)X^TY
=X^TZY<aX^TY$.
Since $X>0$ and $Y>0$, we have
$X^TY>0$, and hence $\lambda(Z)<a$.
\end{proof}

For a vertex $v$ of positive degree in a
graph $G$, we define
\begin{align}\label{eq9}
    M(v)=d(v)+\frac{1}{d(v)}
\sum_{w\in N(v)}d(w).
\end{align}
The following result provides an upper bound
for the signless Laplacian spectral radius
in terms of $M(v)$.

\begin{lemma}
\textup{\cite{on_three_conjectures_by_feng_yu}}
\label{lem2}
Let $G$ be a connected graph with at least
one edge. Then $q(G)\le\max_{v\in V(G)}M(v)$.
Equality holds only if $G$ is regular
or semiregular bipartite.
\end{lemma}

We next establish two structural
properties of bowtie-free graphs
that will be useful in our proofs.

\begin{lemma}\label{lem14}
Let $G$ be a bowtie-free graph and
$v\in V(G)$. Then the matching number
of $G[N(v)]$ is at most one.
Consequently, $G[N(v)]$ is either edgeless
or consists of a star or a triangle,
possibly together with isolated vertices.
\end{lemma}

\begin{proof}
Suppose that $G[N(v)]$ contains two
vertex-disjoint edges $ab$ and $cd$.
Then the triangles $vab$ and $vcd$
share exactly the vertex $v$ and
thus form a bowtie, a contradiction.
Hence the matching number of $G[N(v)]$
is at most one. Now suppose that
$G[N(v)]$ contains at least one edge,
say $ab$.
Since its matching number is at most one,
every edge of $G[N(v)]$ must be incident
with either $a$ or $b$.
If all edges share a common endpoint,
then $G[N(v)]$ consists of a star,
possibly together with isolated vertices. Otherwise, there exist edges $ac$ and
$bd$, where $c,d\notin\{a,b\}$.
Since these two edges cannot be
vertex-disjoint, we must have $c=d$.
Thus $ab$, $ac$, and $bc$ form a triangle.
Moreover, any additional edge would be
vertex-disjoint from at least one of
these three edges, contradicting the
matching number condition.
Therefore, $G[N(v)]$ is a triangle,
possibly together with isolated vertices.
The result follows.
\end{proof}

\begin{lemma}\label{lem15}
Let $G$ be a bowtie-free graph
with $m$ edges and $\delta(G)\ge2$.
Then, for every $v\in V(G)$, $e(N(v))+
e(N(v),V(G)\setminus N[v])
\ge d(v)-1$.
Consequently, $m\ge2d(v)-1$.
\end{lemma}

\begin{proof}
Fix $v\in V(G)$ and put
$d=d(v)$, $N=N(v)$, and
$\overline N=V(G)\setminus N[v]$.
Since $\delta(G)\ge2$, every vertex
of $N$ has at least one neighbor
in $N\cup\overline N$. If $e(N)=0$, every vertex of $N$
must have a neighbor in $\overline N$.
Hence $e(N,\overline N)\ge d$,
and the desired inequality follows. Now suppose that $e(N)>0$.
By Lemma~\ref{lem14}, the nonisolated
vertices of $G[N]$ induce either
a star or a triangle. In either case,
the number of nonisolated vertices
of $G[N]$ is at most $e(N)+1$.
Consequently, at least
$d-e(N)-1$ vertices of $N$
have no neighbor in $N$.
Each such vertex must have a neighbor
in $\overline N$, since $\delta(G)\ge2$.
Therefore, $e(N,\overline N)\ge d-e(N)-1$,
which gives $e(N)+e(N,\overline N)\ge d-1$.

Finally, the edges of $G$ can be
partitioned into the edges incident
with $v$, the edges of $G[N]$,
the edges joining $N$ and
$\overline N$, and the edges of
$G[\overline N]$. Hence $m=d+e(N)+e(N,\overline N)
  +e(\overline N)\ge d+(d-1)=2d-1$.
This completes the proof.
\end{proof}

For the rest of the paper, we denote the class
of connected bowtie-free graphs with $m$ edges
and minimum degree at least two by $\mathcal G$.

%-----------------------------
%-----------------------------

\section{The odd-size case}\label{sec3}

In this section, we prove Theorem~\ref{r1},
which determines the maximum signless Laplacian
spectral radius among graphs in $\mathcal G$
and characterizes the unique extremal graph
for odd values of $m$. Let $m=2k+1$, where $k\ge1$, and let
$S_k=\theta(1,2^k)$. Clearly,
$S_k\in\mathcal G$.
We first, determine the signless Laplacian
spectral radius of $S_k$.

\begin{lemma}\label{lem13}
For $k\ge1$, we have $q(S_k)=\frac{k+4+\sqrt{k^2+8k}}{2}$. In particular, if $k\ge3$, then
$q(S_k)>k+3$.
\end{lemma}

\begin{proof}
Let $u$ and $v$ be the two terminal
vertices of $S_k$. The partition of
$V(S_k)$ into $\{u,v\}$ and
$V(S_k)\setminus\{u,v\}$ is equitable
for $Q(S_k)$, with quotient matrix
\[
B=
\begin{pmatrix}
k+2 & k\\
2 & 2
\end{pmatrix}.
\]
The characteristic polynomial of $B$ is $\det(zI-B)=(z-k-2)(z-2)-2k=z^2-(k+4)z+4$.
By Lemma~\ref{lem4},
$q(S_k)=\lambda_{\max}(B)$.
Consequently, $q(S_k)=\frac{k+4+\sqrt{k^2+8k}}{2}$. 

Moreover, for $k\ge3$, we have $(k+3)^2-(k+4)(k+3)+4=1-k<0$.
Since the polynomial
$z^2-(k+4)z+4$ has positive
leading coefficient, its largest
root is greater than $k+3$.
Thus $q(S_k)>k+3$, as required.
\end{proof}

\begin{proof}[\textbf{Proof of Theorem~\ref{r1}}]
We first consider $k=1,2$.
If $k=1$, then $m=3$. Since $G$ is
connected and $\delta(G)\ge2$, we have
$G\cong C_3=S_1$.

If $k=2$, then $m=5$. Since $\delta(G)\ge2$, the degree-sum
formula gives $2|V(G)|\le
\sum_{v\in V(G)}d(v)=2m=10$. Thus $|V(G)|\le5$. A simple graph
with five edges has at least four
vertices. If $|V(G)|=4$, then
$G$ is obtained from $K_4$ by deleting
one edge, so $G\cong S_2$.
If $|V(G)|=5$, then every vertex
has degree two, and connectedness
implies $G\cong C_5$.
Since $q(C_5)=4<3+\sqrt5=q(S_2)$
by Lemma~\ref{lem13}, the unique
maximizer in $\mathcal G$ is $S_2$.

Now assume $k\ge3$, and let
$G\in\mathcal G$. We shall show that
either $G\cong S_k$ or
$q(G)<q(S_k)$. By Lemma~\ref{lem15}, $2k+1=m\ge2\Delta(G)-1$,
and hence $\Delta(G)\le k+1$.
We distinguish two cases according
to the value of $\Delta(G)$.

\medskip
\noindent\textbf{Case 1.}
$\Delta(G)\le k$. Fix $v\in V(G)$ and put
$d=d(v)$, $N=N(v)$, and
$\overline N=V(G)\setminus N[v]$.
Since $m=d+e(N)+e(N,\overline N)+e(\overline N)$ and
$\sum_{x\in N}d(x)
=d+2e(N)+e(N,\overline N)$, we obtain $\sum_{x\in N}d(x)=m+e(N)-e(\overline N)$.
As $e(\overline N)\ge0$ and
$m=2k+1$, it follows that
\begin{equation}\label{eq1}
\sum_{x\in N}d(x)
\le2k+1+e(N).
\end{equation}
Since $\delta(G)\ge2$, we have $d\ge2$.
By Lemma~\ref{lem14}, the graph
$G[N]$ is either edgeless, a star,
or a triangle, possibly together
with isolated vertices. Consequently,
\begin{align}\label{eq10}
e(N)\le
\begin{cases}
1, & d=2,\\
3, & d=3,\\
d-1, & d\ge4.
\end{cases}
\end{align}
We now estimate $M(v)$ in each of these
three cases, using its definition in
\eqref{eq9}.

If $d=2$, then \eqref{eq1} gives $\sum_{x\in N}d(x)
\le2k+2$. Hence
\begin{equation}\label{eq2}
M(v)
\le2+\frac{2k+2}{2}
=k+3<q(S_k),
\end{equation}
where the strict inequality follows
from Lemma~\ref{lem13}.

If $d=3$, then \eqref{eq1} yields
$\sum_{x\in N}d(x)\le2k+4$,
and therefore
$M(v)\le3+\frac{2k+4}{3}
=\frac{2k+13}{3}$.
Moreover, $(\frac{2k+13}{3})^2
-(k+4)\frac{2k+13}{3}+4=\frac{-2k^2-11k+49}{9}<0$,
where the last inequality holds
for every $k\ge3$.
Since the quadratic polynomial
$z^2-(k+4)z+4$ has positive
leading coefficient, the preceding
inequality implies that
$\frac{2k+13}{3}$ lies between
its two roots. As $q(S_k)$ is its
largest root, we obtain
\begin{equation}\label{eq3}
M(v)<q(S_k).
\end{equation}

Finally, suppose that $4\le d\le k$,
where the upper bound follows from
$\Delta(G)\le k$.
By \eqref{eq1} and \eqref{eq10},
we obtain
$M(v)=d+\frac{1}{d}
\sum_{x\in N}d(x)
\le d+\frac{2k+d}{d}
=d+1+\frac{2k}{d}$.
Consider the function
$f(x)=x+1+2k/x$ for $x>0$.
Since $f''(x)=\frac{4k}{x^3}>0$,
the function $f$ is strictly convex.
Therefore, its maximum on $[4,k]$
is attained at one of the endpoints.
Since $k\ge4$, we have
$f(4)=5+\frac{k}{2}\le k+3$
and $f(k)=k+3$. It follows that
\begin{equation}\label{eq4}
M(v)\le k+3<q(S_k),
\end{equation}
again by Lemma~\ref{lem13}.

Combining \eqref{eq2}, \eqref{eq3},
and \eqref{eq4}, we conclude that
$M(v)<q(S_k)$ for every
$v\in V(G)$. Hence Lemma~\ref{lem2}
gives $q(G)\le\max_{v\in V(G)}M(v)
<q(S_k)$.

\medskip
\noindent\textbf{Case 2.}
$\Delta(G)=k+1$. Choose $u\in V(G)$ with $d(u)=k+1$,
and put $N=N(u)$ and
$\overline N=V(G)\setminus N[u]$.
Since $m=2k+1$, we have $e(N)+e(N,\overline N)+e(\overline N)
=m-d(u)=k$. On the other hand, Lemma~\ref{lem15}
gives $e(N)+e(N,\overline N)
\ge d(u)-1=k$. Combining these two relations,
we obtain
\begin{equation}\label{eq7}
e(\overline N)=0,\qquad
e(N)+e(N,\overline N)=k.
\end{equation}

By Lemma~\ref{lem14}, the graph
$G[N]$ is either edgeless, a star,
or a triangle, possibly together
with isolated vertices.

If $G[N]$ is edgeless, then every
vertex of $N$ must have a neighbor
in $\overline N$, since $\delta(G)\ge2$.
Hence $e(N,\overline N)\ge k+1$,
contradicting \eqref{eq7}. If $G[N]$ contains a triangle,
then Lemma~\ref{lem14} implies that
$G[N]$ consists of this triangle
together with $k-2$ isolated vertices.
Since $e(N)=3$, equation \eqref{eq7}
gives $e(N,\overline N)=k-3$.
However, as $\delta(G)\ge2$,
each of the $k-2$ isolated vertices
of $G[N]$ must have a neighbor in
$\overline N$. Hence
$e(N,\overline N)\ge k-2$,
a contradiction.

Therefore, $G[N]=K_{1,t}\cup\overline K_{k-t}$
for some $1\le t\le k$.
Let $v_0$ be the center of the star,
let $S$ be its set of $t$ leaves,
and let $R$ be the set of the
remaining $k-t$ isolated vertices.
Since $e(N)=t$, equation \eqref{eq7}
gives $e(N,\overline N)=k-t=|R|$.
Every vertex of $R$ has at least
one neighbor in $\overline N$,
because $\delta(G)\ge2$.
As the total number of edges
between $N$ and $\overline N$
equals $|R|$, each vertex of $R$
has exactly one neighbor in
$\overline N$, and no vertex of
$\{v_0\}\cup S$ has a neighbor
in $\overline N$.

If $R=\emptyset$, then
$e(N,\overline N)=0$.
Since $e(\overline N)=0$ and
$G$ is connected, we must have
$\overline N=\emptyset$.
Consequently,
$G\cong\theta(1,2^k)=S_k$. Now suppose that $R\ne\emptyset$.
Then $e(N,\overline N)=|R|>0$,
so $\overline N\ne\emptyset$.
Since $e(\overline N)=0$ and
$\delta(G)\ge2$, every vertex
of $\overline N$ has at least
two neighbors in $N$.
Therefore, $|R|=e(N,\overline N)\ge2$. Let $X=(X_v)_{v\in V(G)}$ be
a positive unit Perron vector
of $Q(G)$. Choose
$w^\ast\in\overline N$ such that $X_{w^\ast}
=\max_{w\in\overline N}X_w$.
For every edge $rw$ with
$r\in R$ and
$w\in\overline N\setminus\{w^\ast\}$,
delete $rw$ and add $rw^\ast$.
Let $G'$ be the resulting graph.
Since each vertex of $R$ has
exactly one neighbor in $\overline N$,
these edge moves do not create
multiple edges. 

By the choice of $w^\ast$, we have
$X_{w^\ast}\ge X_w$ for every
$w\in\overline N$. Since $X>0$,
it follows that $(X_r+X_{w^\ast})^2
\ge(X_r+X_w)^2$.
Using \eqref{eq11}, we obtain $X^TQ(G')X-X^TQ(G)X=\sum_{\substack{rw\in E(G)\\
r\in R,\;w\ne w^\ast}}
\bigl[
(X_r+X_{w^\ast})^2
-(X_r+X_w)^2
\bigr]\ge0$.
Since $X$ is a unit Perron vector
of $Q(G)$, the Rayleigh quotient
characterization gives $q(G)=X^TQ(G)X
\le X^TQ(G')X
\le q(G')$.

Since $e(\overline N)=0$ and every
edge joining $N$ to $\overline N$
has one endpoint in $R$, after
the edge moves, every vertex of
$\overline N\setminus\{w^\ast\}$
becomes isolated, while $w^\ast$
is adjacent to every vertex of $R$. Let $C$ be the connected component
of $G'$ induced by
$\{u,v_0,w^\ast\}\cup S\cup R$.
The remaining vertices of $G'$
are isolated. Since isolated
vertices do not affect the
signless Laplacian spectral radius,
we have $q(G)\le q(G')=q(C)$.
Therefore, it remains to prove
that $q(C)<q(S_k)$.

Put $q_0=q(S_k)$.
Let $(a,b)^T>0$ be a positive
eigenvector of the quotient matrix
$B$ in Lemma~\ref{lem13},
corresponding to $q_0$.
Then
\begin{equation}\label{eq8}
q_0a=(k+2)a+kb,\qquad
q_0b=2a+2b.
\end{equation}
In particular, $\frac{b}{a}=\frac{2}{q_0-2}$. We define a positive vector
$Y=(Y_z)_{z\in V(C)}$ by
\[
Y_u=Y_{v_0}=Y_{w^\ast}=a,
\qquad
Y_z=b\quad(z\in S\cup R).
\]
Here the vertex labels and the
sets $S$ and $R$ are retained
from the construction of $G$. We show that $Q(C)Y\le q_0Y$
coordinatewise, with strict
inequality in at least one coordinate.

Since $d_C(u)=k+1$ and
$|S|+|R|=k$, equation \eqref{eq8}
gives $(Q(C)Y)_u=d_C(u)Y_u+
\sum_{z\in N_C(u)}Y_z=(k+1)a+a+(|S|+|R|)b=(k+2)a+kb=q_0a=q_0Y_u$. 

For every $z\in S\cup R$,
we have $d_C(z)=2$, and both
neighbors of $z$ have
$Y$-coordinate $a$. Hence $(Q(C)Y)_z=2b+2a
=q_0b=q_0Y_z$ by \eqref{eq8}.

Next, since $d_C(v_0)=|S|+1$,
we have $(Q(C)Y)_{v_0}
=(|S|+2)a+|S|b$.
Using \eqref{eq8} and
$|S|+|R|=k$, we obtain $q_0Y_{v_0}-(Q(C)Y)_{v_0}=\big[(k+2)a+kb\big]-\big[(|S|+2)a+|S|b\big]=|R|(a+b)>0$,
where the last inequality follows
from $R\ne\emptyset$ and $a,b>0$. Thus, $(Q(C)Y)_{v_0}<q_0Y_{v_0}$.

Finally, $w^\ast$ is adjacent
to precisely the vertices of $R$.
Therefore, $(Q(C)Y)_{w^\ast}=|R|(a+b)$.
Since $|S|\ge1$, we have
$|R|=k-|S|\le k-1$.
Moreover, Lemma~\ref{lem13}
gives $q_0>k+3$, and hence $\frac{b}{a}
=\frac{2}{q_0-2}
<\frac{2}{k+1}$.
Consequently, $(Q(C)Y)_{w^\ast}=|R|(a+b)<(k-1)a
\left(1+\frac{2}{k+1}\right)=\left(k+1-\frac{4}{k+1}\right)a<q_0a=q_0Y_{w^\ast}$,
where the last inequality again
follows from $q_0>k+3$.

Thus $Q(C)Y\le q_0Y$
coordinatewise, with strict
inequality at the coordinates
corresponding to $v_0$ and $w^\ast$.
Since $C$ is connected,
$Q(C)$ is nonnegative,
irreducible, and symmetric. Lemma~\ref{lem11}
therefore gives $q(C)=\lambda(Q(C))<q_0=q(S_k)$.
Combining this with
$q(G)\le q(C)$ yields $q(G)<q(S_k)$.

Hence, in Case 2, either
$G\cong S_k$ or $q(G)<q(S_k)$.
Together with Case 1 and the
small cases $k=1,2$, this proves
that, for every odd size $m=2k+1$,
the graph $S_k=\theta(1,2^k)$ is the
unique maximizer of the signless Laplacian
spectral radius in $\mathcal G$.
The maximum value is given by
Lemma~\ref{lem13}.
\end{proof}

%-----------------------------
%-----------------------------

\section{The even-size case and a parity comparison}\label{sec4}

In this section, we first prove
Theorem~\ref{r2}, which determines
the maximum signless Laplacian spectral
radius among graphs in $\mathcal G$
and characterizes the unique extremal
graph for even values of $m$.
We then establish
Corollary~\ref{cor:bowtie-parity}
by comparing the extremal values
for consecutive sizes.

For the proof of Theorem~\ref{r2},
let $m=2k$, where $k\ge2$,
and let $G\in\mathcal G$.
We first consider $k=2,3$
and then treat the general case $k\ge4$.

\begin{proof}[\textbf{\boldmath Proof of
Theorem~\ref{r2} for $k=2,3$}]
If $k=2$, then $m=2k=4$.
By Lemma~\ref{lem15}, we have
$m\ge2\Delta(G)-1$, and hence
$\Delta(G)\le2$. Since $\delta(G)\ge2$,
every vertex of $G$ has degree two.
As $G$ is connected and has four edges,
we obtain $G\cong C_4$ and $q(G)=4$.

Now let $k=3$, so that $m=2k=6$.
The graph $K_4$ is bowtie-free,
has minimum degree three, and satisfies
$q(K_4)=6$.
We show that $q(G)<6$ whenever
$G\not\cong K_4$. By Lemma~\ref{lem15},
$6=m\ge2\Delta(G)-1$,
which gives $\Delta(G)\le3$.
If every vertex of $G$ had degree
three, then the degree-sum formula
would give
$3|V(G)|=2m=12$,
so $|V(G)|=4$ and $G\cong K_4$.
Thus, if $G\not\cong K_4$,
there exists a vertex of degree
two. Let $Y$ be the all-ones column
vector indexed by $V(G)$.
Since $Q(G)=D(G)+A(G)$, we have
$(Q(G)Y)_v=2d(v)\le 2\Delta(G)\le6=6Y_v$
for every $v\in V(G)$.
Moreover, the inequality is strict
at a vertex of degree two.
As $G$ is connected, $Q(G)$
is nonnegative,
irreducible, and symmetric.
Lemma~\ref{lem11} therefore gives
$q(G)=\lambda(Q(G))<6=q(K_4)$.
Hence $K_4$ is the unique
maximizer when $k=3$.
\end{proof}

We next consider $k\ge4$ and let
$T_k=\theta(1,2^{k-2},3)$.
Clearly, $T_k\in\mathcal G$.
Put $q_k=q(T_k)$.
We first determine $q_k$ and establish
an identity that will be used in
the subsequent proofs.

\begin{lemma}\label{lem:bowtie-even-spectral}
For $k\ge4$, the number $q_k$ is the
largest root of $p_k(z)=z^3-(k+6)z^2+(3k+14)z-16=0$.
Moreover, putting $b=\frac{2}{q_k-2}$ and $c=\frac{1}{q_k-3}$,
we have $q_k=k+1+(k-2)b+c$.
\end{lemma}

\begin{proof}
Consider the partition of $V(T_k)$
into the two terminal vertices,
their $k-2$ common neighbors,
and the two internal vertices of
the path of length three.
This partition is equitable for
$Q(T_k)$, with quotient matrix
\[
B_k=
\begin{pmatrix}
k+1 & k-2 & 1\\
2 & 2 & 0\\
1 & 0 & 3
\end{pmatrix}.
\]
Its characteristic polynomial is $\det(zI-B_k)=(z-k-1)(z-2)(z-3)-2(k-2)(z-3)-(z-2)=z^3-(k+6)z^2+(3k+14)z-16$. By Lemma~\ref{lem4},
$q_k=\lambda_{\max}(B_k)$.
Hence $q_k$ is the largest root
of $p_k(z)=0$.

Let $(1,b,c)^T$ be a positive
eigenvector of $B_k$ corresponding
to $q_k$, normalized so that its
first coordinate is one.
The eigenvalue equations give $q_k=k+1+(k-2)b+c$,
$q_kb=2+2b$ and $q_kc=1+3c$.
Consequently, $b=\frac{2}{q_k-2}$
and $c=\frac{1}{q_k-3}$,
which completes the proof.
\end{proof}

We next establish several lower bounds
for $q_k$ that will be used in the
subsequent comparisons.

\begin{lemma}\label{lem:bowtie-even-lower}
For $k\ge4$, we have
$q_k>k+2$ and $q_k>k+3-\frac5k$.
Moreover, $q_5>\frac{22}{3}$, and
$q_k>k+3-\frac4k$ for $5\le k\le7$.
Finally, $q_k>k+2+\frac1{k-1}$
for $k\ge5$.
\end{lemma}

\begin{proof}
By Lemma~\ref{lem:bowtie-even-spectral},
$q_k$ is the largest root of
$p_k(z)=z^3-(k+6)z^2+(3k+14)z-16=0$.
Since $p_k$ has positive leading
coefficient, $p_k(z)<0$ implies
$z<q_k$.

Substituting $z=k+2$, we obtain
$p_k(k+2)=-(k-2)^2<0$.
Hence $q_k>k+2$. Also, we have $p_k\left(k+3-\frac5k\right)
=-\frac{16k^3-25k^2-75k+125}{k^3}$.
For $k\ge4$, the numerator satisfies $16k^3-25k^2-75k+125=16(k-4)^3+167(k-4)^2+493(k-4)+449>0$.
Therefore, $q_k>k+3-\frac5k$.

For $k=5,6,7$, direct substitution
gives $p_5\left(\frac{22}{3}\right)=-\frac{14}{27}<0$,
$p_6\left(\frac{25}{3}\right)=-\frac{107}{27}<0$ and $p_7\left(\frac{66}{7}\right)=-\frac{1198}{343}<0$.
Consequently,
$q_5>\frac{22}{3}$,
$q_6>\frac{25}{3}$, and
$q_7>\frac{66}{7}$. 
Since $\frac{22}{3}>\frac{36}{5}
=5+3-\frac45$,
$\frac{25}{3}=6+3-\frac46$, and
$\frac{66}{7}=7+3-\frac47$,
we obtain
$q_k>k+3-\frac4k$
for $5\le k\le7$.

It remains to show that
$q_k>k+2+\frac1{k-1}$
for every $k\ge5$.
For $k=5$, we have $q_5>\frac{22}{3}>5+2+\frac1{5-1}$. For $k=6$, we obtain $q_6>\frac{25}{3}>
6+2+\frac15$. Finally, for $k\ge7$, $\left(k+3-\frac5k\right)
-\left(k+2+\frac1{k-1}\right)=\frac{k(k-7)+5}{k(k-1)}>0$. Combining this with
$q_k>k+3-\frac5k$ gives
$q_k>k+2+\frac1{k-1}$.
This completes the proof.
\end{proof}

We next establish an upper bound
for $M(v)$ at vertices of degree
at most $k-1$.

\begin{lemma}\label{lem:bowtie-even-degree}
Let $G\in\mathcal G$ have $m=2k$
edges, where $k\ge4$, and let
$v\in V(G)$ satisfy
$2\le d(v)\le k-1$.
Then $M(v)<q_k$.
\end{lemma}

\begin{proof}
Put $d=d(v)$, $N=N(v)$, and
$\overline N=V(G)\setminus N[v]$.
Since
$m=d+e(N)+e(N,\overline N)+e(\overline N)$
and
$\sum_{x\in N}d(x)
=d+2e(N)+e(N,\overline N)$,
we obtain
\begin{equation}\label{eq:bowtie-even-degree-sum}
\sum_{x\in N}d(x)
=2k+e(N)-e(\overline N).
\end{equation}

Suppose first that $d=2$.
If $e(N)=0$, then
\eqref{eq:bowtie-even-degree-sum}
gives
$M(v)=d+\frac{1}{d}\sum_{x\in N}d(x)
\le2+\frac{2k}{2}=k+2$.
If $e(N)=1$, we show that
$e(\overline N)\ge1$.
Suppose otherwise that
$e(\overline N)=0$.
Since $\delta(G)\ge2$ and $|N|=2$,
every vertex of $\overline N$ must be
adjacent to both vertices of $N$.
Consequently, $e(N,\overline N)=2|\overline N|$
is even. On the other hand,
the edge count gives
$e(N,\overline N)=2k-d-e(N)=2k-3$,
which is odd, a contradiction.
Thus $e(\overline N)\ge1$, and
\eqref{eq:bowtie-even-degree-sum}
yields
$M(v)\le2+\frac{2k+1-1}{2}=k+2$.
Therefore, in either case,
$M(v)\le k+2<q_k$ by
Lemma~\ref{lem:bowtie-even-lower}.

Now suppose that $d=3$.
By Lemma~\ref{lem14}, we have
$e(N)\le3$. Using
\eqref{eq:bowtie-even-degree-sum},
we obtain
$M(v)\le3+\frac{2k+3}{3}
=\frac{2k}{3}+4$.
For $k\ge6$, we have
$\frac{2k}{3}+4\le k+2<q_k$
by Lemma~\ref{lem:bowtie-even-lower}.
For $k=5$, the preceding bound
gives $M(v)\le\frac{22}{3}<q_5$,
again by Lemma~\ref{lem:bowtie-even-lower}. For $k=4$, we refine the estimate
by considering the possible values
of $e(N)$.
If $e(N)\le1$, then
\eqref{eq:bowtie-even-degree-sum}
gives
$M(v)\le3+\frac{8+1}{3}=6$. If $e(N)=2$, then $G[N]$
is a path $abc$, with edges
$ab$ and $bc$. The edge count
gives
$e(N,\overline N)+e(\overline N)=2k-d-2=3$.
Suppose that $e(\overline N)=0$.
Since $\delta(G)\ge2$, every
vertex of $\overline N$ must have
at least two neighbors in $N$.
As $e(N,\overline N)=3$, this forces
$\overline N=\{w\}$, with $w$ adjacent
to all three vertices of $N$.
But then the triangles $vab$
and $wbc$ share exactly one
vertex, namely $b$, contradicting
the bowtie-free condition.
Therefore $e(\overline N)\ge1$, and
\eqref{eq:bowtie-even-degree-sum}
gives
$M(v)\le3+\frac{8+2-1}{3}=6$. If $e(N)=3$, then $G[N]$
is a triangle on vertices $a,b,c$,
and $e(N,\overline N)+e(\overline N)=2$.
Since $G$ is connected,
we have $e(N,\overline N)\ge1$.
If $e(\overline N)=1$, then
$e(N,\overline N)=1$.
However, both endpoints of the
unique edge in $G[\overline N]$ must
have a neighbor in $N$,
since $\delta(G)\ge2$.
This is impossible.
Hence $e(\overline N)=0$ and
$e(N,\overline N)=2$.
Since $\delta(G)\ge2$, we must
have $\overline N=\{w\}$, where $w$
is adjacent to two vertices
of $N$, say $a$ and $b$.
Then the triangles $vac$
and $wab$ share exactly
one vertex, namely $a$,
again contradicting
bowtie-freeness. Thus $M(v)\le6=k+2<q_k$ for $k=4$,
by Lemma~\ref{lem:bowtie-even-lower}.
This completes the case $d=3$.

Finally, suppose that
$4\le d\le k-1$.
This implies that $k\ge5$.
By Lemma~\ref{lem14}, we have
$e(N)\le d-1$. Therefore, by
\eqref{eq:bowtie-even-degree-sum},
we obtain
$M(v)\le d+\frac{2k+d-1}{d}
=d+1+\frac{2k-1}{d}$.
Consider the function
$f(x)=x+1+(2k-1)/x$ for $x>0$.
Since $f''(x)=2(2k-1)/x^3>0$,
the function $f$ is strictly convex.
Thus its maximum on $[4,k-1]$
is attained at an endpoint. If $k=5$, then $[4,k-1]=\{4\}$, and
$f(4)=\frac{29}{4}
=k+2+\frac1{k-1}$.
For $k\ge6$, we have $f(4)=5+\frac{2k-1}{4}
\le k+2
<k+2+\frac1{k-1}$, and $f(k-1)
=k+\frac{2k-1}{k-1}
=k+2+\frac1{k-1}$.
Consequently, $M(v)\le k+2+\frac1{k-1}
<q_k$
by Lemma~\ref{lem:bowtie-even-lower}.
This completes the proof.
\end{proof}

To complete the proof of Theorem~\ref{r2},
we introduce the following auxiliary graphs.
In four lemmas, we establish
that their signless Laplacian spectral
radii are strictly less than $q_k$.
In each construction, all specified vertices
and vertex sets are pairwise disjoint.

For $k\ge4$ and $\ell=2$, or for
$k\ge8$ and $\ell=3$, let $H_{k,\ell}$
be the graph with vertex set
$\{u,v,w\}\cup S\cup R$, where
$|S|=k-\ell-1$ and $|R|=\ell$,
and edge set $E(H_{k,\ell})=\{uv,vw\}\cup\{us,vs:s\in S\}\cup\{ur,wr:r\in R\}$.

For $k\ge4$ and $\ell\in\{1,2\}$,
or for $k\ge8$ and $\ell=3$,
let $L_{k,\ell}$ be the graph
with vertex set
$\{u,v,w,s_0\}\cup S\cup R$,
where $|S|=k-\ell-2$ and
$|R|=\ell$, and edge set $E(L_{k,\ell})=\{uv,us_0,vs_0,s_0w\}\cup\{us,vs:s\in S\}\cup\{ur,wr:r\in R\}$.

For $k\ge8$, let $U_k$ be the graph
with vertex set
$\{u,v,r_0,r_1,r_2,w_1,w_2\}\cup S$,
where $|S|=k-4$, and edge set $E(U_k)=\{uv\}
\cup\{us,vs:s\in S\}\cup\{ur_0,ur_1,ur_2\}\cup\{r_0w_1,r_0w_2,
r_1w_1,r_2w_2\}$.

\begin{lemma}\label{lem:bowtie-even-H}
For $k\ge4$, we have $q(H_{k,2})<q_k$.
Moreover, for $k\ge8$, we have
$q(H_{k,3})<q_k$.
\end{lemma}

\begin{proof}
Put $q=q_k$, $b=\frac{2}{q-2}$, and
$c=\frac{1}{q-3}$.
By Lemma~\ref{lem:bowtie-even-spectral},
we have $q=k+1+(k-2)b+c$.
Let $\ell=2$ with $k\ge4$, or
$\ell=3$ with $k\ge8$.
We construct a positive vector $Y$
on $H_{k,\ell}$ and show that
$Q(H_{k,\ell})Y\le qY$ coordinatewise,
with strict inequality at some coordinates.

For $\ell\in\{2,3\}$, define
$\beta_\ell=\frac{q-\ell}
{(q-1)(q-\ell-2)}$ and
$\gamma_\ell=\frac{q+\ell-2}
{(q-1)(q-\ell-2)}$.
By Lemma~\ref{lem:bowtie-even-lower},
we have $q>k+2$, so $q>6$
when $\ell=2$ and $q>10$
when $\ell=3$.
Thus $\beta_\ell,\gamma_\ell>0$. Define a vector
$Y=(Y_x)_{x\in V(H_{k,\ell})}$ by
\[
Y_u=Y_v=1,\qquad
Y_s=b\quad(s\in S),\qquad
Y_r=\beta_\ell\quad(r\in R),\qquad
Y_w=\gamma_\ell.
\]
Clearly, $Y>0$.
By the definitions of $\beta_\ell$ and
$\gamma_\ell$, we obtain $(q-2)\beta_\ell-1
=$ \linebreak $\frac{(q-2)(q-\ell)
-(q-1)(q-\ell-2)}
{(q-1)(q-\ell-2)}
=\gamma_\ell$ and $(q-\ell-1)\gamma_\ell-\ell\beta_\ell=\frac{(q-\ell-1)(q+\ell-2)
-\ell(q-\ell)}
{(q-1)(q-\ell-2)}
=1$.
Using $(q-2)\beta_\ell=1+\gamma_\ell$,
for every $r\in R$, we have
$(Q(H_{k,\ell})Y)_r
=2\beta_\ell+1+\gamma_\ell
=q\beta_\ell=qY_r$.
Similarly, using
$(q-\ell-1)\gamma_\ell-\ell\beta_\ell=1$,
we obtain
$(Q(H_{k,\ell})Y)_w
=(\ell+1)\gamma_\ell+1+\ell\beta_\ell
=q\gamma_\ell=qY_w$.
For every $s\in S$, using
$b=\frac{2}{q-2}$, we also have
$(Q(H_{k,\ell})Y)_s
=2b+2=qb=qY_s$. It remains to examine the coordinates
corresponding to $u$ and $v$.
By the definition of $H_{k,\ell}$,
we have $d(u)=k$, $d(v)=k-\ell+1$,
and $|S|=k-\ell-1$.
Using $q=k+1+(k-2)b+c$,
we therefore obtain
\begin{align}
    qY_u-(Q(H_{k,\ell})Y)_u
&=q-\bigl(k+1+(k-\ell-1)b
+\ell\beta_\ell\bigr)=(\ell-1)b+c-\ell\beta_\ell,\label{eq12}\\
qY_v-(Q(H_{k,\ell})Y)_v&=q-\bigl(k-\ell+2+(k-\ell-1)b
+\gamma_\ell\bigr)=(\ell-1)(1+b)+c-\gamma_\ell\label{eq13}
\end{align}
Suppose first that $\ell=2$.
Substituting the expressions for
$b$, $c$, and $\beta_2$ in \eqref{eq12}, we obtain $qY_u-(Q(H_{k,2})Y)_u=\frac{2}{q-2}+\frac{1}{q-3}
-\frac{2(q-2)}{(q-4)(q-1)}=\frac{q^3-9q^2+20q-8}
{(q-4)(q-3)(q-2)(q-1)}$.
Since $q>6$, every factor in
the denominator is positive.
Moreover, $q^3-9q^2+20q-8=(q-6)(q-1)(q-2)+4>0$.
Consequently,
$qY_u-(Q(H_{k,2})Y)_u>0$. Next, using the expression for
$\gamma_2$, we have $1-\gamma_2=1-\frac{q}{(q-4)(q-1)}=\frac{q(q-6)+4}
{(q-4)(q-1)}>0$,
where the last inequality follows
from $q>6$.
Thus $\gamma_2<1$, and \eqref{eq13} gives $qY_v-(Q(H_{k,2})Y)_v=1+b+c-\gamma_2=(1-\gamma_2)+b+c>0$,
since $b,c>0$.

Now suppose that $\ell=3$.
Proceeding similarly to $\ell=2$,
substituting the expressions for
$b$, $c$, and $\beta_3$ into
\eqref{eq12}, we obtain $qY_u-(Q(H_{k,3})Y)_u=\frac{4}{q-2}+\frac{1}{q-3}
-\frac{3(q-3)}{(q-5)(q-1)}=\frac{2q^2(q-10)+46q-16}{(q-5)(q-3)(q-2)(q-1)}>0$, as $q>10$. Similarly, using the expression
for $\gamma_3$, we obtain $1-\gamma_3=1-\frac{q+1}{(q-5)(q-1)}=\frac{q(q-7)+4}
{(q-5)(q-1)}>0$.
Hence $\gamma_3<1$, and \eqref{eq13} yields $qY_v-(Q(H_{k,3})Y)_v=2(1+b)+c-\gamma_3=(1-\gamma_3)+1+2b+c>0$.

Thus, for both values of $\ell$,
we have $Q(H_{k,\ell})Y\le qY$
coordinatewise, with strict inequality
at the coordinates corresponding to
$u$ and $v$.
Since $H_{k,\ell}$ is connected,
$Q(H_{k,\ell})$ is nonnegative,
irreducible, and symmetric.
Lemma~\ref{lem11} therefore gives
$q(H_{k,\ell})<q=q_k$,
as required.
\end{proof}

\begin{lemma}\label{lem:bowtie-even-L23}
For $k\ge4$, we have $q(L_{k,2})<q_k$.
Moreover, for $k\ge8$, we have
$q(L_{k,3})<q_k$.
\end{lemma}

\begin{proof}
For $k=4$, we have
$L_{4,2}\cong H_{4,2}$.
Indeed, an isomorphism is obtained
by mapping $s_0$ to $v$, $v$ to
the unique vertex of $S$ in $H_{4,2}$,
and fixing $u,w$ and the vertices of $R$.
Thus Lemma~\ref{lem:bowtie-even-H}
gives $q(L_{4,2})<q_4$.

Now let $\ell=2$ with $k\ge5$,
or $\ell=3$ with $k\ge8$.
Put $q=q_k$, $b=\frac{2}{q-2}$,
and $c=\frac{1}{q-3}$.
By Lemma~\ref{lem:bowtie-even-spectral},
we have $q=k+1+(k-2)b+c$.
Moreover, Lemma~\ref{lem:bowtie-even-lower}
gives $q>k+2\ge7$.

Define $\Phi_\ell(q)
=(q-\ell-1)(q-3)(q-2)-(q-2)-\ell(q-3)$,
and let $\gamma_\ell=\frac{(\ell+2)q-(3\ell+4)}
{\Phi_\ell(q)}$, $\alpha_\ell=\frac{2+\gamma_\ell}{q-3}$ and $\beta_\ell
=\frac{1+\gamma_\ell}{q-2}$. We first establish that
$0<\gamma_\ell<1$ and
$0<\alpha_\ell<1$.
Since $q>7$ and $\ell\le3$,
we have $q-\ell-1>3$ and $\frac1{q-3}+\frac{\ell}{q-2}
<\frac14+\frac35<1$.
Consequently, $\frac{\Phi_\ell(q)}
{(q-3)(q-2)}
=q-\ell-1-\frac1{q-3}
-\frac{\ell}{q-2}>2$,
so $\Phi_\ell(q)>0$.
Furthermore, $\gamma_\ell=
\big(\frac2{q-3}+\frac{\ell}{q-2}\big)
/\big(q-\ell-1-\frac1{q-3}
-\frac{\ell}{q-2}\big)$.
The numerator is positive and satisfies $\frac2{q-3}+\frac{\ell}{q-2}
<\frac12+\frac35=\frac{11}{10}$.
Since the denominator exceeds $2$,
we obtain $0<\gamma_\ell<\frac{11}{20}<1$.
Furthermore, $0<\alpha_\ell
=\frac{2+\gamma_\ell}{q-3}
<\frac34<1$,
and $\beta_\ell>0$. Let
$Y=(Y_x)_{x\in V(L_{k,\ell})}$
be the vector given by
\[
Y_u=Y_v=1,\qquad
Y_s=b\quad(s\in S),
\qquad Y_{s_0}=\alpha_\ell,\qquad
Y_r=\beta_\ell\quad(r\in R),\qquad
Y_w=\gamma_\ell.
\]
Clearly, $Y>0$.
We show that
$Q(L_{k,\ell})Y\le qY$
coordinatewise, with strict inequality
at some coordinates.

By the definitions of
$\alpha_\ell$ and $\beta_\ell$,
we have $(q-3)\alpha_\ell=2+\gamma_\ell$ and $(q-2)\beta_\ell=1+\gamma_\ell$.
Also, the definition of $\gamma_\ell$
gives $\left(q-\ell-1-\frac1{q-3}
-\frac{\ell}{q-2}\right)\gamma_\ell
=\frac2{q-3}+\frac{\ell}{q-2}$.
Rearranging, we obtain $(q-\ell-1)\gamma_\ell
=\frac{2+\gamma_\ell}{q-3}
+\frac{\ell(1+\gamma_\ell)}{q-2}=\alpha_\ell+\ell\beta_\ell$.

Using these identities, we have $(Q(L_{k,\ell})Y)_{s_0}
=3\alpha_\ell+2+\gamma_\ell
=q\alpha_\ell=qY_{s_0}$ and $(Q(L_{k,\ell})Y)_w
=(\ell+1)\gamma_\ell
+\alpha_\ell+\ell\beta_\ell
=q\gamma_\ell=qY_w$. Furthermore, for every $r\in R$, $(Q(L_{k,\ell})Y)_r
=2\beta_\ell+1+\gamma_\ell
=q\beta_\ell=qY_r$ and for every $s\in S$, using
$b=\frac{2}{q-2}$, we have
$(Q(L_{k,\ell})Y)_s
=2b+2=qb=qY_s$.

It remains to examine the coordinates
corresponding to $u$ and $v$.
By the definition of $L_{k,\ell}$,
we have $d(u)=k$, $d(v)=k-\ell$,
and $|S|=k-\ell-2$.
Using $q=k+1+(k-2)b+c$,
we therefore obtain 
\begin{align}
    qY_u-(Q(L_{k,\ell})Y)_u=q-\bigl(k+1+(k-\ell-2)b
+\alpha_\ell+\ell\beta_\ell\bigr)=\ell b+c-\alpha_\ell-\ell\beta_\ell,\label{eq14}\\
qY_v-(Q(L_{k,\ell})Y)_v=q-\bigl(k-\ell+1+(k-\ell-2)b
+\alpha_\ell\bigr)=\ell+\ell b+c-\alpha_\ell \label{eq15}.
\end{align}
Since $\ell\ge2$, $\alpha_\ell<1$,
and $b,c>0$, equation \eqref{eq15}
gives
$qY_v-(Q(L_{k,\ell})Y)_v>0$. We now show that
$qY_u-(Q(L_{k,\ell})Y)_u>0$.

Suppose first that $\ell=2$.
Expanding the definitions gives $\Phi_2(q)=q^3-8q^2+18q-10$, $\gamma_2=\frac{2(2q-5)}{\Phi_2(q)}$,
$\alpha_2=\frac{2(q^2-5q+5)}{\Phi_2(q)}$ and $\beta_2=\frac{q^2-6q+10}{\Phi_2(q)}$.
Consequently, $qY_u-(Q(L_{k,2})Y)_u=2b+c-\alpha_2-2\beta_2=\frac4{q-2}+\frac1{q-3}
-\frac{4q^2-22q+30}{\Phi_2(q)}
=\frac{(q^2-10q+20)(q^2-2q-2)}
{(q-3)(q-2)\Phi_2(q)}$. Since $k\ge5$,
Lemma~\ref{lem:bowtie-even-lower}
gives $q>k+2+\frac1{k-1}\ge\frac{29}{4}$.
It follows that $q^2-10q+20
=(q-5)^2-5
>\frac{81}{16}-5
=\frac1{16}>0$. Moreover, $q>7$ implies
$q^2-2q-2=(q-1)^2-3>0$.
Since $\Phi_2(q)>0$, we obtain $qY_u-(Q(L_{k,2})Y)_u>0$.

Now suppose that $\ell=3$.
Expanding the definitions gives $\Phi_3(q)=q^3-9q^2+22q-13$, $\gamma_3=\frac{5q-13}{\Phi_3(q)}$, $\alpha_3=\frac{2q^2-12q+13}{\Phi_3(q)}$ and $\beta_3=\frac{q^2-7q+13}{\Phi_3(q)}$. Using these expressions, we obtain $qY_u-(Q(L_{k,3})Y)_u=3b+c-\alpha_3-3\beta_3=\frac6{q-2}+\frac1{q-3}
-\frac{5q^2-33q+52}{\Phi_3(q)}=\frac{2q^4-25q^3+87q^2-73q-52}
{(q-3)(q-2)\Phi_3(q)}$. Since $k\ge8$,
Lemma~\ref{lem:bowtie-even-lower}
gives $q>k+2\ge10$.
Writing $q=10+t$, where $t>0$,
the numerator becomes $2t^4+55t^3+537t^2+2167t+2918>0$.
Since $\Phi_3(q)>0$, it follows that
$qY_u-(Q(L_{k,3})Y)_u>0$.

Thus, for both values of $\ell$,
we have $Q(L_{k,\ell})Y\le qY$
coordinatewise, with strict inequality
at the coordinates corresponding to
$u$ and $v$.
Since $L_{k,\ell}$ is connected,
$Q(L_{k,\ell})$ is nonnegative,
irreducible, and symmetric.
Lemma~\ref{lem11} therefore gives
$q(L_{k,\ell})<q=q_k$.
Together with the case $k=4$
considered at the beginning,
this completes the proof.
\end{proof}

\begin{lemma}\label{lem:bowtie-even-L1}
For $k\ge4$, we have $q(L_{k,1})<q_k$.
\end{lemma}

\begin{proof}
Put $q=q_k$, $b=\frac{2}{q-2}$,
and $c=\frac{1}{q-3}$.
By Lemma~\ref{lem:bowtie-even-spectral},
we have $q=k+1+(k-2)b+c$.
Moreover, Lemma~\ref{lem:bowtie-even-lower}
gives $q>k+2$. Let $R=\{r\}$ in the definition
of $L_{k,1}$, so that $|S|=k-3$.
Define
$\tau=\frac{2+(k-2)b}{q-k+2}$,
$\alpha=1+b-\tau$, and
$\gamma=\frac{\alpha+c}{q-2}$.

We first establish that
$0<\tau<1$, $0<\alpha<1$,
and $0<\gamma<c$.
Since $b,c>0$, we have
$q-k+2=3+(k-2)b+c
>2+(k-2)b>0$.
Hence $0<\tau<1$.
Moreover, using $(q-2)b=2$,
we obtain $\tau-b=\frac{2+(k-2)b-(q-k+2)b}
{q-k+2}=\frac{(2k-6)b}{q-k+2}>0$.
Consequently, since $\tau<1$ and
$\tau>b>0$, we have
$0<\alpha=1+b-\tau<1$.
Furthermore, $0<\gamma=\frac{\alpha+c}{q-2}
<\frac{1+c}{q-2}=c$,
where the last equality follows
from $c=\frac{1}{q-3}$. Let $Y=(Y_x)_{x\in V(L_{k,1})}$
be such that
\[
Y_u=1,\qquad Y_v=\tau,\qquad
Y_s=b\quad(s\in S),\qquad
Y_{s_0}=\alpha,\qquad
Y_r=c,\qquad Y_w=\gamma.
\]
Clearly, $Y>0$.
We show that $Q(L_{k,1})Y\le qY$
coordinatewise, with strict inequality
at some coordinates.

Since $d(u)=k$, using
$\tau+\alpha=1+b$, we obtain $(Q(L_{k,1})Y)_u=k+\tau+(k-3)b+\alpha+c=k+1+(k-2)b+c=q=qY_u$. 
At $v$, since $d(v)=k-1$,
using $\alpha=1+b-\tau$, we obtain
$qY_v-(Q(L_{k,1})Y)_v=q\tau-\bigl((k-1)\tau
+1+(k-3)b+\alpha\bigr)=(q-k+2)\tau-2-(k-2)b=0$,
where the last equality follows
from the definition of $\tau$.
Similarly, using the definition of $\gamma$, we obtain
$(Q(L_{k,1})Y)_w
=2\gamma+\alpha+c
=q\gamma=qY_w$. For every $s\in S$, using
$b=\frac{2}{q-2}$ and $\tau<1$, we have $qY_s-(Q(L_{k,1})Y)_s
=qb-(2b+1+\tau)=1-\tau>0$.
At the unique vertex $r\in R$,
using $c=\frac{1}{q-3}$ and $\gamma<c$, we obtain $qY_r-(Q(L_{k,1})Y)_r
=qc-(2c+1+\gamma)=c-\gamma>0$.

It remains to examine the
coordinate corresponding to $s_0$.
Since $d(s_0)=3$, we have $qY_{s_0}-(Q(L_{k,1})Y)_{s_0}=q\alpha - (3\alpha+1+\tau+\gamma)=(q-3)\alpha-1-\tau-\gamma=(q-2)(1-\tau)-b-\gamma$,
where the last equality follows
from $\alpha=1+b-\tau$
and $(q-2)b=2$. By the definition of $\tau$ and
$q=k+1+(k-2)b+c$, we obtain $1-\tau
=\frac{q-k+2-2-(k-2)b}
{q-k+2}=\frac{1+c}{q-k+2}$. 
Since $q>k+2$, we have
$q-2>k$ and $q-3>k-1$, and hence
$b=\frac{2}{q-2}<\frac2k$ and
$c=\frac{1}{q-3}<\frac1{k-1}$.
Also, we already have $\gamma<c$. Suppose first that $k=4$.
Using $q=k+1+(k-2)b+c$ together with $b<\frac12$ and
$c<\frac13$, we obtain $q-k+2=3+2b+c
<3+1+\frac13=\frac{13}{3}$.
Consequently, $1-\tau=\frac{1+c}{q-k+2}>\frac3{13}$.
Since $q-2>4$, it follows that $qY_{s_0}-(Q(L_{4,1})Y)_{s_0}=(q-2)(1-\tau)-b-\gamma>4\cdot\frac3{13}
-\frac12-\frac13=\frac7{78}>0$. Now suppose that $k\ge5$.
Since $b<\frac2k$ and
$c<\frac1{k-1}$, we have $q-k+2
=3+(k-2)b+c<3+\frac{2(k-2)}k
+\frac1{k-1}=5-\frac4k+\frac1{k-1}<5$,
where the last inequality holds
for every $k\ge5$.
Thus $1-\tau=\frac{1+c}{q-k+2}
>\frac15$.
Using $q-2>k$, $b<\frac2k$,
and $\gamma<c<\frac1{k-1}$,
we obtain $qY_{s_0}-(Q(L_{k,1})Y)_{s_0}=(q-2)(1-\tau)-b-\gamma>\frac{k}{5}-\frac2k-\frac1{k-1}\ge1-\frac25-\frac14
=\frac7{20}>0$.

Therefore, for every $k\ge4$,
we have $Q(L_{k,1})Y\le qY$
coordinatewise, with strict inequality
at the coordinates corresponding to
$s_0$, every vertex of $S$, and $r$.
Since $L_{k,1}$ is connected,
$Q(L_{k,1})$ is nonnegative,
irreducible, and symmetric.
Lemma~\ref{lem11} therefore gives
$q(L_{k,1})<q=q_k$,
as required.
\end{proof}

\begin{lemma}\label{lem:bowtie-even-U}
For $k\ge8$, we have $q(U_k)<q_k$.
\end{lemma}

\begin{proof}
Put $q=q_k$, $b=\frac{2}{q-2}$,
and $c=\frac{1}{q-3}$.
By Lemma~\ref{lem:bowtie-even-spectral},
we have $q=k+1+(k-2)b+c$.
Moreover, Lemma~\ref{lem:bowtie-even-lower}
gives $q>k+2\ge10$.
Define $\eta=\frac{1+2c}{q-3}
=\frac{q-1}{(q-3)^2}$.
Since $q>10$, we have $\eta>0$.
Also, $(q-3)^2-(q-1)
=(q-5)(q-2)>0$,
and hence $\eta<1$. Let $Y=(Y_x)_{x\in V(U_k)}$
be the vector given by
\[
\begin{aligned}
Y_u=Y_v=1,\qquad
Y_s=b\quad(s\in S),\qquad
Y_{r_0}=\eta,\qquad
Y_{r_1}=Y_{r_2}=Y_{w_1}=Y_{w_2}=c.
\end{aligned}
\]
Clearly, $Y>0$.
We show that $Q(U_k)Y\le qY$
coordinatewise, with strict inequality
at some coordinates.

For every $s\in S$, using
$b=\frac{2}{q-2}$, we obtain $(Q(U_k)Y)_s=2b+2=qb=qY_s$.
At $r_0$, the definition of $\eta$
gives $(Q(U_k)Y)_{r_0}
=3\eta+1+2c=q\eta=qY_{r_0}$.
Similarly, for $i=1,2$, using
$c=\frac{1}{q-3}$, we obtain $(Q(U_k)Y)_{r_i}
=2c+1+c=qc=qY_{r_i}$, and $qY_{w_i}-(Q(U_k)Y)_{w_i}
=qc-(2c+\eta+c)=1-\eta>0$. At $u$, since $d(u)=k$, using
$q=k+1+(k-2)b+c$, we obtain $qY_u-(Q(U_k)Y)_u
=q-\bigl(k+1+(k-4)b
+\eta+2c\bigr)=2b-c-\eta=\frac{2(q^2-8q+14)}
{(q-3)^2(q-2)}>0$,
where the last inequality follows
from $q>10$ and
$q^2-8q+14=q(q-8)+14>0$. Finally, at $v$, since $d(v)=k-3$,
we have $qY_v-(Q(U_k)Y)_v
=q-\bigl((k-3)+1+(k-4)b\bigr)=3+2b+c>0$.

Therefore, $Q(U_k)Y\le qY$
coordinatewise, with strict inequality
at the coordinates corresponding to
$u$, $v$, $w_1$, and $w_2$.
Since $U_k$ is connected,
$Q(U_k)$ is nonnegative,
irreducible, and symmetric.
Thus, by Lemma~\ref{lem11},
we conclude that $q(U_k)<q_k$.
\end{proof}

We are now ready to complete the proof
of Theorem~\ref{r2} for $k\ge4$.

\begin{proof}[\textbf{\boldmath Proof of
Theorem~\ref{r2} for $k\ge4$}]
Let $G\in\mathcal G$ have $m=2k$
edges, where $k\ge4$.
Since $T_k\in\mathcal G$ and
$q_k=q(T_k)$, it suffices to show
that either $G\cong T_k$ or
$q(G)<q_k$. By Lemma~\ref{lem15}, we have
$2k=m\ge2\Delta(G)-1$,
and hence $\Delta(G)\le k$.
If $\Delta(G)\le k-1$, then
Lemma~\ref{lem:bowtie-even-degree}
gives $M(v)<q_k$ for every
$v\in V(G)$. Consequently,
Lemma~\ref{lem2} yields
$q(G)\le\max_{v\in V(G)}M(v)<q_k$. We may therefore suppose that
$\Delta(G)=k$.
Choose $u\in V(G)$ with $d(u)=k$,
and put $N=N(u)$ and
$\overline N=V(G)\setminus N[u]$.
Since $m=2k$, the edge count gives
\begin{equation}\label{eq:bowtie-even-main-count}
e(N)+e(N,\overline N)+e(\overline N)=k.
\end{equation}
By Lemma~\ref{lem14}, the graph
$G[N]$ is either edgeless
or consists of a triangle or a star,
possibly together with isolated vertices. We consider
these possibilities separately.

\medskip
\noindent\textbf{Case 1.}
$G[N]$ is edgeless.
Since $\delta(G)\ge2$, every vertex
of $N$ has at least one neighbor
in $\overline N$. Thus
$e(N,\overline N)\ge k$, and
\eqref{eq:bowtie-even-main-count}
implies $e(N,\overline N)=k$
and $e(\overline N)=0$.
Consequently, every vertex of $N$
has degree two, and hence
$M(u)=k+\frac{2k}{k}=k+2$. For $x\in N$, let $w$ be its
unique neighbor in $\overline N$.
Since $d(u)=k$ and $d(w)\le k$,
we have $M(x)=2+\frac{k+d(w)}2\le k+2$.
For every $w\in\overline N$,
all its neighbors lie in $N$
and have degree two. Therefore, $M(w)=d(w)+2\le k+2$.
Thus $M(x)\le k+2$ for every
$x\in V(G)$. By Lemmas~\ref{lem2}
and~\ref{lem:bowtie-even-lower},
we obtain
$q(G)\le k+2<q_k$.

\medskip
\noindent\textbf{Case 2.}
$G[N]$ consists of a triangle
and $k-3$ isolated vertices.
Let $R$ be the set of isolated
vertices of $G[N]$, so that
$|R|=k-3$.
Since $\delta(G)\ge2$, every vertex
of $R$ has at least one neighbor
in $\overline N$. Hence
$e(N,\overline N)\ge k-3$.
As $e(N)=3$, the identity
\eqref{eq:bowtie-even-main-count}
gives
$e(N,\overline N)+e(\overline N)=k-3$.
Consequently,
$e(N,\overline N)=k-3$
and $e(\overline N)=0$.
Thus every vertex of $R$ has
exactly one neighbor in $\overline N$,
and the three vertices of the
triangle have no neighbors in
$\overline N$. If $k=4$, then $|R|=1$,
and the unique edge between
$R$ and $\overline N$ has an
end vertex in $\overline N$
of degree one, contradicting
$\delta(G)\ge2$.
Therefore, this case is impossible
when $k=4$. Now suppose that $k\ge5$.
Let $X=(X_x)_{x\in V(G)}>0$
be a Perron vector of $Q(G)$.
Choose $w\in\overline N$ such that
$X_w=\max_{z\in\overline N}X_z$.
For every edge $rz$ with $r\in R$
and $z\in\overline N\setminus\{w\}$,
replace $rz$ by $rw$.
Since each vertex of $R$ has
exactly one neighbor in
$\overline N$, these replacements
do not create multiple edges.
Moreover, $X_w\ge X_z$ implies $(X_r+X_w)^2-(X_r+X_z)^2\ge0$. Let $G'$ be the graph obtained
after all these replacements.
By the Rayleigh quotient identity
\eqref{eq11}, we have $X^TQ(G')X-X^TQ(G)X
=\sum_{\substack{rz\in E(G)\\
r\in R,\ z\in\overline N\setminus\{w\}}}
\left[(X_r+X_w)^2
-(X_r+X_z)^2\right]\ge0$. Consequently, $q(G)
=\frac{X^TQ(G)X}{X^TX}\le\frac{X^TQ(G')X}{X^TX}
\le q(G')$. Let $\widetilde{G}$ be the graph obtained
from $G'$ by deleting all isolated vertices.
Then $\widetilde{G}$ consists of $K_4$
together with a new vertex $w$ joined
to one vertex $u$ of $K_4$ by
$k-3$ internally disjoint paths
of length two.
Since deleting isolated vertices
does not change the signless
Laplacian spectral radius, we obtain
$q(G)\le q(G')=q(\widetilde{G})$.

We next show that
$q(\widetilde{G})<k+2$.
Let $Y=(Y_x)_{x\in V(\widetilde{G})}$
be the vector given by
\[
\begin{aligned}
Y_u=1,\quad
Y_x=\frac1{k-3}
\quad(x\in V(K_4)\setminus\{u\}),\quad
Y_r=\frac5{4k+3}\quad(r\in R),
\quad
Y_w=\frac{k-3}{4k+3}.
\end{aligned}
\]
Clearly, $Y>0$.
We establish that
$Q(\widetilde{G})Y\le(k+2)Y$
coordinatewise, with strict
inequality at $u$. For every
$x\in V(K_4)\setminus\{u\}$,
we have $(Q(\widetilde{G})Y)_x
=3Y_x+Y_u+2Y_x=\frac5{k-3}+1=\frac{k+2}{k-3}
=(k+2)Y_x$, and for every $r\in R$, we have $(Q(\widetilde{G})Y)_r
=2Y_r+Y_u+Y_w=\frac{10}{4k+3}+1
+\frac{k-3}{4k+3}=\frac{5(k+2)}{4k+3}
=(k+2)Y_r$.
Similarly, at $w$, we obtain $(Q(\widetilde{G})Y)_w
=(k-3)(Y_w+Y_r)=\frac{(k-3)(k+2)}{4k+3}=(k+2)Y_w$. Finally, at $u$, since $d(u)=k$,
we obtain $(k+2)Y_u-(Q(\widetilde{G})Y)_u=k+2-\left(k+\frac3{k-3}
+\frac{5(k-3)}{4k+3}\right)=2-\frac3{k-3}
-\frac{5(k-3)}{4k+3}=\frac{3(k^2-24)}
{(k-3)(4k+3)}>0$,
where the last inequality follows
from $k\ge5$. Thus $Q(\widetilde{G})Y\le(k+2)Y$
coordinatewise, with strict
inequality at $u$.
Since $\widetilde{G}$ is connected,
$Q(\widetilde{G})$ is nonnegative,
irreducible, and symmetric.
By Lemma~\ref{lem11}, we obtain
$q(\widetilde{G})<k+2$.
Therefore, by
Lemma~\ref{lem:bowtie-even-lower}, $q(G)\le q(\widetilde{G})<k+2<q_k$.

\medskip
\noindent\textbf{Case 3.}
$G[N]$ consists of a star,
possibly together with isolated vertices.
Write
$G[N]=K_{1,t}\cup\overline{K}_\ell$,
where $t+\ell=k-1$ and $t\ge1$.
Let $v$ be the center of the star,
$S$ its set of $t$ leaves, and
$R$ the set of $\ell$ isolated vertices.
Since $e(N)=t$, the identity
\eqref{eq:bowtie-even-main-count}
gives
\begin{equation}\label{eq:bowtie-even-star-count}
e(N,\overline N)+e(\overline N)=\ell+1.
\end{equation}
If $\ell=0$, then
\eqref{eq:bowtie-even-star-count}
gives $e(N,\overline N)+e(\overline N)=1$.
Since $G$ is connected, we have
$e(N,\overline N)=1$
and $e(\overline N)=0$.
The unique edge between
$N$ and $\overline N$ would
have an end vertex in
$\overline N$ of degree one,
contradicting $\delta(G)\ge2$.
Thus $1\le\ell\le k-2$. Since $\delta(G)\ge2$, every vertex
of $R$ has at least one neighbor
in $\overline N$. Hence $e(N,\overline N)\ge\ell$,
and \eqref{eq:bowtie-even-star-count}
implies $e(\overline N)\in\{0,1\}$. We consider these two possibilities separately.

\smallskip
\noindent\textbf{Subcase 3.1.}
$e(\overline N)=1$.
Then \eqref{eq:bowtie-even-star-count}
gives $e(N,\overline N)=\ell$.
Consequently, every vertex of $R$
has exactly one neighbor in
$\overline N$, and no vertex
of $\{v\}\cup S$ has a neighbor
in $\overline N$.
Since $\delta(G)\ge2$, both
end vertices of the unique edge
in $G[\overline N]$ must have
neighbors in $R$. In particular,
$\ell\ge2$. If $\ell\ge3$, then
$d(v)=t+1=k-\ell\le k-3$,
and every vertex of $S\cup R$
has degree two.
Since both end vertices of the
unique edge in $G[\overline N]$
have neighbors in $R$, each has
at most $\ell-1$ such neighbors.
Consequently, every vertex of
$\overline N$ has degree at most
$\ell\le k-2$.
Hence Lemma~\ref{lem:bowtie-even-degree}
gives $M(x)<q_k$ for every
$x\in V(G)\setminus\{u\}$.
Moreover, since $t=k-\ell-1$
and $\ell\ge3$, we have $M(u)
=k+\frac{(t+1)+2t+2\ell}{k}
=k+3-\frac{\ell+2}{k}
\le k+3-\frac5k<q_k$,
where the last inequality follows
from Lemma~\ref{lem:bowtie-even-lower}.
Thus, by Lemma~\ref{lem2},
we obtain $q(G)<q_k$.

Now suppose that $\ell=2$.
Since $e(N,\overline N)=\ell=2$
and $e(\overline N)=1$,
the minimum-degree condition
forces $\overline N=\{w_1,w_2\}$,
where $w_1w_2\in E(G)$.
Writing $R=\{r_1,r_2\}$,
we may assume, after relabeling,
that $r_iw_i\in E(G)$
for $i=1,2$. Put $q=q_k$, $b=\frac{2}{q-2}$,
and $c=\frac{1}{q-3}$.
By Lemma~\ref{lem:bowtie-even-spectral},
we have $q=k+1+(k-2)b+c$.
Moreover, Lemma~\ref{lem:bowtie-even-lower}
gives $q>k+2\ge6$.
Let $Y=(Y_x)_{x\in V(G)}$
be the vector given by
\[
Y_u=Y_v=1,\qquad
Y_s=b\quad(s\in S),\qquad
Y_{r_i}=Y_{w_i}=c\quad(i=1,2).
\]
Clearly, $Y>0$.
We show that $Q(G)Y\le qY$
coordinatewise, with strict inequality
at some coordinates. For every $s\in S$, using
$(q-2)b=2$, we obtain
$(Q(G)Y)_s=2b+2=qb=qY_s$.
Similarly, for $i=1,2$, using
$(q-3)c=1$, we obtain
$(Q(G)Y)_{r_i}=2c+1+c
=qc=qY_{r_i}$.
At $w_i$, we have
$qY_{w_i}-(Q(G)Y)_{w_i}
=qc-4c=(q-4)c>0$. At $u$, since $d(u)=k$,
using $t=k-3$ and
$q=k+1+(k-2)b+c$, we obtain $qY_u-(Q(G)Y)_u
=q-\bigl(k+1+(k-3)b+2c\bigr)=b-c=\frac{q-4}{(q-2)(q-3)}>0$.
Finally, at $v$, since
$d(v)=t+1=k-2$, we have $qY_v-(Q(G)Y)_v
=q-\bigl(k-2+1+(k-3)b\bigr)=2+b+c>0$. Therefore, $Q(G)Y\le qY$
coordinatewise, with strict inequality
at $u$, $v$, $w_1$, and $w_2$.
By Lemma~\ref{lem11}, we conclude
that $q(G)<q=q_k$.

\smallskip
\noindent\textbf{Subcase 3.2.}
$e(\overline N)=0$.
By \eqref{eq:bowtie-even-star-count},
we have $e(N,\overline N)=\ell+1$.
Since every vertex of $R$ has
at least one neighbor in $\overline N$,
at least $\ell$ of these $\ell+1$
edges are incident with vertices of $R$.
Choose one edge joining each vertex
of $R$ to $\overline N$.
Since $e(N,\overline N)=\ell+1$,
exactly one edge remains,
which we call the additional edge.
Consequently,
$d(v)\le t+2=k-\ell+1$,
and every vertex of $S\cup R$
has degree at most three.
Moreover, since $e(\overline N)=0$,
every vertex of $\overline N$
has neighbors only in $N$,
and hence has degree at most
$e(N,\overline N)=\ell+1$.

Suppose first that $\ell\ge4$.
Since $4\le\ell\le k-2$,
we have $k\ge6$,
$d(v)\le k-\ell+1\le k-3$,
$\ell+1\le k-1$, and
$3\le k-1$.
Hence Lemma~\ref{lem:bowtie-even-degree}
gives $M(x)<q_k$ for every
$x\in V(G)\setminus\{u\}$.
Moreover, since $d(u)=k$,
$e(N)=t$, and
$e(N,\overline N)=\ell+1$,
we have
$\sum_{y\in N}d(y)
=k+2t+\ell+1$.
Thus, using $t=k-\ell-1$
and $\ell\ge4$, we obtain $M(u)
=k+\frac{k+2t+\ell+1}{k}=k+3-\frac{\ell+1}{k}\le k+3-\frac5k<q_k$,
where the last inequality follows
from Lemma~\ref{lem:bowtie-even-lower}.
Therefore, Lemma~\ref{lem2}
gives $q(G)<q_k$.

Next suppose that $\ell=3$.
Since $\ell\le k-2$, we have $k\ge5$.
We first consider $5\le k\le7$.
In this case, since $t=k-4$,
we have $d(v)\le t+2=k-2$,
every vertex of $S\cup R$
has degree at most three,
and every vertex of $\overline N$
has degree at most four.
Since $5\le k\le7$,
all these degrees are at most
$k-1$. Thus Lemma~\ref{lem:bowtie-even-degree}
again gives $M(x)<q_k$
for every $x\in V(G)\setminus\{u\}$.
Moreover, since
$e(N)=t=k-4$ and
$e(N,\overline N)=4$, we have $\sum_{y\in N}d(y)
=k+2(k-4)+4=3k-4$.
Hence $M(u)=k+\frac{3k-4}{k}
=k+3-\frac4k<q_k$,
where the last inequality follows
from Lemma~\ref{lem:bowtie-even-lower}.
Thus, by Lemma~\ref{lem2},
we obtain $q(G)<q_k$.

It remains to consider
$\ell=3$ with $k\ge8$,
or $\ell\in\{1,2\}$.
Since $e(\overline N)=0$,
every vertex of $\overline N$
has neighbors only in $N$.
Moreover, $\delta(G)\ge2$
implies that each such vertex
has at least two neighbors in $N$.
Therefore, $2|\overline N|
\le e(N,\overline N)=\ell+1$.
Since $|R|=\ell\ge1$ and
every vertex of $R$ has a neighbor
in $\overline N$, we also have
$\overline N\ne\emptyset$.
Consequently,
$|\overline N|\in\{1,2\}$
when $\ell=3$, whereas
$|\overline N|=1$
when $\ell\in\{1,2\}$.

Suppose that $\ell=3$ and $k\ge8$.
Then $t=k-4$, $|R|=3$,
and $e(N,\overline N)=4$. If $|\overline N|=1$, write
$\overline N=\{w\}$.
Every vertex of $R$ must be
adjacent to $w$.
The additional edge must
join $w$ either to $v$
or to a vertex of $S$. If this edge is $vw$, then
$G\cong H_{k,3}$.
If the additional edge is
$s_0w$ for some $s_0\in S$,
then $G\cong L_{k,3}$.
By Lemmas~\ref{lem:bowtie-even-H}
and~\ref{lem:bowtie-even-L23},
we obtain $q(G)<q_k$
in either case. 

Now suppose that $|\overline N|=2$, and write $\overline N=\{w,z\}$.
Since $\delta(G)\ge2$, $e(\overline N)=0$ and
$e(N,\overline N)=4$,
we must have
$d(w)=d(z)=2$. Suppose first that the
additional edge is incident
with $v$ or with some
$s_0\in S$.
In either case, the four edges between
$N$ and $\overline N$ have
distinct end vertices in $N$.
Consequently,
$N(w)\cap N(z)=\emptyset$. Let $X=(X_x)_{x\in V(G)}>0$
be a Perron vector of $Q(G)$.
After relabeling $w$ and $z$
if necessary, we may assume
that $X_w\ge X_z$.
For each $x\in N(z)$,
replace the edge $zx$ by $wx$.
Since $N(w)\cap N(z)=\emptyset$,
none of these replacements
creates a multiple edge. Let $G'$ be the resulting graph.
By the Rayleigh quotient identity
\eqref{eq11}, we obtain $X^TQ(G')X-X^TQ(G)X=\sum_{x\in N_G(z)}
\left[(X_x+X_w)^2
-(X_x+X_z)^2\right]\ge0$.
Consequently, $q(G)
=\frac{X^TQ(G)X}{X^TX}\le\frac{X^TQ(G')X}{X^TX}
\le q(G')$. After the replacements of edges, in $G'$, $z$
becomes isolated, while $w$ is
adjacent to all three vertices
of $R$ and to the end vertex
in $N\setminus R$ of the
additional edge.
Thus, after deleting the isolated
vertex $z$, the remaining graph
is isomorphic to $H_{k,3}$
if the additional edge is
incident with $v$, and to
$L_{k,3}$ if it is incident
with $s_0\in S$. Since deleting isolated vertices
does not change the signless
Laplacian spectral radius,
Lemmas~\ref{lem:bowtie-even-H}
and~\ref{lem:bowtie-even-L23}
give $q(G)<q_k$ in both cases.

Finally, suppose that the
additional edge is incident
with a vertex of $R$.
Then one vertex of $R$ has
two neighbors in $\overline N$,
while each of the other two
vertices has exactly one.
As $d(w)=d(z)=2$, these
adjacencies force
$G\cong U_k$. By Lemma~\ref{lem:bowtie-even-U},
we obtain $q(G)<q_k$.
This settles $\ell=3$ for $k\ge8$.
Together with the preceding argument
for $5\le k\le7$, this completes
the analysis for $\ell=3$.

Next suppose that $\ell=2$.
Since $t=k-\ell-1=k-3\ge1$,
we have $k\ge4$.
Moreover, $e(N,\overline N)=3$.
As already established,
$|\overline N|=1$ when
$\ell\in\{1,2\}$.
Write $\overline N=\{w\}$
and $R=\{r_1,r_2\}$.
Since every vertex of $R$
has a neighbor in $\overline N$,
both $r_1$ and $r_2$ are
adjacent to $w$.
Thus the third edge between
$N$ and $\overline N$ must join $w$
either to $v$ or to some
vertex $s_0\in S$.
If the third edge is $vw$,
then $G\cong H_{k,2}$.
If it is $s_0w$, then
$G\cong L_{k,2}$.
These are the only possibilities,
since all three edges between
$N$ and $\overline N$
have now been accounted for.
By Lemmas~\ref{lem:bowtie-even-H}
and~\ref{lem:bowtie-even-L23},
we obtain $q(G)<q_k$
in either case.

Finally, suppose that $\ell=1$,
where $k\ge4$.
Then $t=k-2$,
$e(N,\overline N)=2$,
and, as already established,
$|\overline N|=1$.
Write $\overline N=\{w\}$
and $R=\{r\}$.
Since $\delta(G)\ge2$
and $r$ has no neighbor
in $N$, the edge $rw$
must be present.
The remaining edge between
$N$ and $\overline N$
cannot also be incident with $r$,
since $G$ is simple.
Consequently, it must join
$w$ either to $v$
or to some vertex $s_0\in S$. If this edge is $s_0w$,
then $G\cong L_{k,1}$,
and Lemma~\ref{lem:bowtie-even-L1}
gives $q(G)<q_k$. If the edge is $vw$, then
$uv$, the $k-2$ paths $u-s-v$
for $s\in S$, and the path
$u-r-w-v$ are internally disjoint
paths between $u$ and $v$
of lengths $1$, $2$, and $3$,
respectively.
Thus $G\cong\theta(1,2^{k-2},3)=T_k$.

Thus, in Case 3, either
$G\cong T_k$ or $q(G)<q_k$.
Combining this with Cases 1 and 2
completes the analysis for
$\Delta(G)=k$, while the case
$\Delta(G)\le k-1$ was settled earlier.
Since $T_k=\theta(1,2^{k-2},3)
\in\mathcal G$ and $q(T_k)=q_k$,
where $q_k$ is the largest root of
$z^3-(k+6)z^2+(3k+14)z-16=0$,
we conclude that $q(G)\le q_k$
for every $G\in\mathcal G$ with
$m=2k$, where $k\ge4$, with equality
if and only if $G\cong T_k$.
The previously established cases
$k=2,3$ complete the proof of
Theorem~\ref{r2}.
\end{proof}

We conclude this section by proving Corollary~\ref{cor:bowtie-parity}.

\begin{proof}[\textbf{\boldmath Proof of
Corollary~\ref{cor:bowtie-parity}}]
Recall that $F(m)$ denotes the maximum
signless Laplacian spectral radius
among connected bowtie-free graphs
with $m$ edges and minimum degree
at least two.
Let $k\ge4$.
By Theorem~\ref{r1}, we have $r_k:=F(2k-1)
=\frac{k+3+\sqrt{k^2+6k-7}}{2}$.
Thus $r_k$ is the largest root of $z^2-(k+3)z+4=0$.
In particular, $r_k>k+2$,
since $k^2+6k-7>(k+1)^2$
for $k\ge4$.

By Theorem~\ref{r2},
$F(2k)=q_k$, where $q_k$
is the largest root of
$p_k(z)=z^3-(k+6)z^2
+(3k+14)z-16$.
Since $r_k^2=(k+3)r_k-4$,
we also have
$r_k^3=(k+3)r_k^2-4r_k$.
Consequently, $p_k(r_k)
=r_k^3-(k+6)r_k^2
  +(3k+14)r_k-16=-3r_k^2+(3k+10)r_k-16=-3\bigl((k+3)r_k-4\bigr)
  +(3k+10)r_k-16=r_k-4>0$, where the last inequality follows from $r_k>k+2\ge6$ as $k\ge4$. On the other hand, direct substitution gives $p_k(k+2)=-(k-2)^2<0$ and $p_k'(k+2)=k^2-k+2>0$.
Moreover, for every $z\ge k+2$, $p_k''(z)=6z-2(k+6)\ge4k>0$.
Thus $p_k'$ is strictly increasing
on $[k+2,\infty)$ and remains positive
throughout this interval. Consequently,
$p_k$ is strictly increasing on
$[k+2,\infty)$.
Since $r_k>k+2$ and
$p_k(k+2)<0<p_k(r_k)$,
the largest root $q_k$ of $p_k$
satisfies $k+2<q_k<r_k$.
Therefore, $F(2k)<F(2k-1)$.

Next, since $p_k(k+3)=5k-1>0$,
the strict monotonicity of $p_k$
on $[k+2,\infty)$, together with
$p_k(k+2)<0$, implies
$q_k<k+3$.
By Theorem~\ref{r1}, we also have $F(2k+1)
=\frac{k+4+\sqrt{k^2+8k}}{2}$.
Since $k^2+8k-(k+2)^2=4(k-1)>0$,
we obtain
$\sqrt{k^2+8k}>k+2$, and hence
$F(2k+1)>k+3$.
Therefore, $F(2k)=q_k<k+3<F(2k+1)$.

Combining these inequalities, we obtain $F(2k-1)>F(2k)<F(2k+1)$
for every $k\ge4$.
In particular, $F(m)$ has a strict
local minimum at every even integer
$m\ge8$, as asserted.
\end{proof}

%-----------------------------
%-----------------------------

\section*{Statements and Declarations} 

\textbf{Competing interests:} There are no competing interests.\par\noindent
\textbf{Data availability:} No datasets were generated or analyzed during the current study.\par\noindent
\textbf{Funding information:} This research received no external funding.

%----------------------------

\bibliographystyle{plain}
\bibliography{biblio}

@article{maxima_Q_delta_by_liu_wang,
  title={Maxima of the {$Q$}-index of graphs with pairs of forbidden subgraphs and minimum degree $\delta \geq 2$},
  author={Liu, Yuxiang and Wang, Ligong},
  journal={Indian J. Pure Appl. Math.},
  pages={1--12},
  year={2026},
  publisher={Springer}
}

@book{matrix_by_horn_johnson,
  title={Matrix analysis},
  author={Horn, Roger A and Johnson, Charles R},
  year={2012},
  publisher={Cambridge university press}
}

@article{spectral_rad_without_by_nikiforov_2010,
  title={The spectral radius of graphs without paths and cycles of specified length},
  author={Nikiforov, Vladimir},
  journal={Linear Algebra Appl.},
  volume={432},
  number={9},
  pages={2243--2256},
  year={2010},
  publisher={Elsevier}
}

@article{maxima_Q_index_by_freitas_nikiforov_patuzzi,
  title={Maxima of the ${Q}$-index: Forbidden $4$-cycle and 5-cycle},
  author={De Freitas, Maria Aguieras and Nikirofov, Vladimir and Patuzzi, Laura},
  journal={Electron. J. Linear Algebra},
  volume={26},
  pages={905--916},
  year={2013}
}

@article{on_three_conjectures_by_feng_yu,
  title={On three conjectures involving the signless {L}aplacian spectral radius of graphs},
  author={Feng, Lihua and Yu, Guihai},
  journal={Publ. Inst. Math. (Beograd) (N.S.)},
  volume={105},
  pages={35--38},
  year={2009},
  publisher={Matemati{\v{c}}ki institut SANU}
}

@book{spectra_by_brouwer_haemers,
  title={Spectra of graphs},
  author={Brouwer, Andries E and Haemers, Willem H},
  year={2011},
  publisher={Springer Science \& Business Media}
}

@article{distance_signless_laplacian_by_atik,
  title={On the distance and distance signless Laplacian eigenvalues of graphs and the smallest Gersgorin disc},
  author={Atik, Fouzul and Panigrahi, Pratima},
  journal={Electron. J. Linear Algebra},
  volume={34},
  pages={191--204},
  year={2018}
}

@book{algebraic_graph_theory_by_godsil,
  title={Algebraic graph theory},
  author={Godsil, Chris and Royle, Gordon F.},
  year={2013},
  publisher={Springer Science \& Business Media}
}

@article{spectral_rad_by_brualdi_hoffman_1985,
  title={On the spectral radius of $(0, 1)$-matrices},
  author={Brualdi, Richard A and Hoffman, Alan J},
  journal={Linear Algebra Appl.},
  volume={65},
  pages={133--146},
  year={1985},
  publisher={Elsevier}
}

@article{history_by_furedi,
    AUTHOR = {F\"uredi, Zolt\'an and Simonovits, Mikl\'os},
     TITLE = {The history of degenerate (bipartite) extremal graph problems},
 JOURNAL = {Erd\"os centennial, Bolyai Soc. Math. Stud.},
    VOLUME = {25},
     PAGES = {169--264},
 PUBLISHER = {J\'anos Bolyai Math. Soc., Budapest},
      YEAR = {2013},
      ISBN = {978-963-9453-18-0; 978-3-642-39285-6},
   MRCLASS = {05-02 (01A70)},
  MRNUMBER = {3203598},
MRREVIEWER = {Felix\ Lazebnik},
       DOI = {10.1007/978-3-642-39286-3\_7},
       URL = {https://doi.org/10.1007/978-3-642-39286-3_7},
}

@article{signless_2k3_by_zhang_wang,
  title={The signless Laplacian spectral radius of $2{K}_3$-free graphs},
  author={Zhang, Yanting and Wang, Ligong},
  journal={Discrete Math.},
  volume={347},
  number={9},
  pages={114075},
  year={2024},
  publisher={Elsevier}
}

@article{maximum_spec_rad_friendship_by_cioaba,
  title={The maximum spectral radius of graphs without friendship subgraphs},
  author={Cioab{\u{a}}, Sebastian and Feng, Lihua and Tait, Michael and Zhang, Xiao-Dong},
  journal={Electron. J. Combin.},
  volume={27},
  number={4},
  year={2020}
}

@article{spectral_linear_forests_by_chen,
  title={Spectral extremal results with forbidding linear forests},
  author={Chen, Ming-Zhu and Liu, A-Ming and Zhang, Xiao-Dong},
  journal={Graphs Combin.},
  volume={35},
  number={1},
  pages={335--351},
  year={2019},
  publisher={Springer}
}

@article{signless_no_intersecting_triangles_by_zhao,
  title={The signless Laplacian spectral radius of graphs with no intersecting triangles},
  author={Zhao, Yanhua and Huang, Xueyi and Guo, Hangtian},
  journal={Linear Algebra Appl.},
  volume={618},
  pages={12--21},
  year={2021},
  publisher={Elsevier}
}

@article{spectral_disjoint_cliques_by_ni,
  title={Spectral Extremal Graphs for Disjoint Cliques},
  author={Ni, Zhenyu and Wang, Jing and Kang, Liying},
  journal={Electron. J. Combin.},
  volume={30},
  pages={1--20},
  year={2023}
}

@article{spectral_extrema_size_forbidden_fan_friendship_theta_by_li,
  title={Spectral extrema of graphs with fixed size: forbidden a fan graph, a friendship graph, or a theta graph},
  author={Li, Shuchao and Zhao, Sishu and Zou, Lantao},
  journal={J. Graph Theory},
  volume={110},
  number={4},
  pages={483--495},
  year={2025},
  publisher={Wiley Online Library}
}

@article{spectral_f2_free_by_chen,
  title={Spectral extrema of ${F_2}$-free graphs with given size revisited},
  author={Chen, Yuan and Li, Shuchao and Zhang, Luying and Zhang, Minjie},
  journal={Discrete Appl. Math.},
  volume={375},
  pages={294--307},
  year={2025},
  publisher={Elsevier}
}

@article{maximum_theta_by_gao_2026_dam,
  title={The maximum spectral radius of graphs without a theta subgraph},
  author={Gao, Jing and Li, Xueliang},
  journal={Discrete Appl. Math.},
  volume={380},
  pages={619--628},
  year={2026},
  publisher={Elsevier}
}

@article{maxima_delta_by_guo_zhang,
author = {Guo, Shu-Guang and Zhang, Rong},
title = {Maxima of the {$Q$}-Spectral Radius of ${C}_3$ $({C}_4)$-Free Graphs with Given Size and Minimum Degree $\delta \ge 2$},
year = {2023},
issue_date = {Oct 2023},
publisher = {Springer-Verlag},
address = {Berlin, Heidelberg},
volume = {39},
number = {5},
pages={102},
issn = {0911-0119},
url = {https://doi.org/10.1007/s00373-023-02685-1},
doi = {10.1007/s00373-023-02685-1},
journal = {Graphs Combin.}
}

@article{spec_ext_by_li_lu_peng,
title = {Spectral extremal graphs for the bowtie},
journal = {Discrete Math.},
volume = {346},
number = {12},
pages = {113680},
year = {2023},
issn = {0012-365X},
doi = {https://doi.org/10.1016/j.disc.2023.113680},
url = {https://www.sciencedirect.com/science/article/pii/S0012365X23003667},
author = {Yongtao Li and Lu Lu and Yuejian Peng}
}

@article{basunia2026characterizationpair,
  author={Basunia, Mainak and Panigrahi, Pratima},
  title={Characterization of graphs attaining the maximum signless {L}aplacian spectral radius under forbidden cycles and theta graphs},
  journal={arXiv preprint arXiv:2609.17154},
  year={2026}
}

@article{chen_wang_zhai_2022_q_cycles,
  author  = {Chen, Wenwen and Wang, Bing and
             Zhai, Mingqing},
  title   = {Signless Laplacian spectral radius
             of graphs without short cycles
             or long cycles},
  journal = {Linear Algebra Appl.},
  volume  = {645},
  pages   = {123--136},
  year    = {2022},
  doi     = {10.1016/j.laa.2022.03.011}
}

@article{liu_miao_xue_2023_q_triangle,
  author  = {Liu, Ruifang and Miao, Lu and
             Xue, Jie},
  title   = {Maxima of the {$Q$}-index of
             non-bipartite {$C_3$}-free graphs},
  journal = {Linear Algebra Appl.},
  volume  = {673},
  pages   = {1--13},
  year    = {2023},
  doi     = {10.1016/j.laa.2023.05.008}
}

@article{miao_liu_xue_2023_q_oddcycles,
  author  = {Miao, Lu and Liu, Ruifang and
             Xue, Jie},
  title   = {Maxima of the {$Q$}-index of
             non-bipartite graphs: Forbidden
             short odd cycles},
  journal = {Discrete Appl. Math.},
  volume  = {340},
  pages   = {104--114},
  year    = {2023},
  doi     = {10.1016/j.dam.2023.06.048}
}

@article{zhai_liu_xue_2022_friendship,
  author  = {Zhai, Mingqing and Liu, Ruifang
             and Xue, Jie},
  title   = {A Unique Characterization of
             Spectral Extrema for Friendship Graphs},
  journal = {Electron. J. Combin.},
  volume  = {29},
  number  = {3},
  pages   = {P3.32},
  year    = {2022},
  doi     = {10.37236/11183}
}

@article{wang_2024_q_leaffree,
  author  = {Wang, Shujing},
  title   = {Maxima of the {$Q$}-index of
             leaf-free graphs with given size},
  journal = {Discrete Appl. Math.},
  volume  = {356},
  pages   = {161--173},
  year    = {2024},
  doi     = {10.1016/j.dam.2024.05.026}
}

@article{chang_tam_wu_2011_partitioned,
  author  = {Chang, Ting-Chung and
             Tam, Bit-Shun and Wu, S.-H.},
  title   = {Theorems on partitioned matrices
             revisited and their applications
             to graph spectra},
  journal = {Linear Algebra Appl.},
  volume  = {434},
  pages   = {559--581},
  year    = {2011},
  doi     = {10.1016/j.laa.2010.09.014}
}
\end{document}